\documentclass[11pt]{article}
\usepackage{amsmath,amsfonts,amssymb,amsthm,enumerate,graphicx,xcolor,url,enumerate}
\usepackage{mathtools}
\usepackage{tikz,authblk}

\RequirePackage{standalone}
 \usepackage{etex} 

\usepackage{enumerate}

\usepackage{comment}
\usepackage{nameref}
\usepackage[colorlinks=true, citecolor =blue, linkcolor = red,pdfencoding=auto, psdextra]{hyperref}
\usepackage[nameinlink]{cleveref}
\usepackage{subfig}
\usepackage{graphicx}

\newtheorem{theorem} {{\textsf{Theorem}}}[section]
\newtheorem{proposition}[theorem]{{\textsf{Proposition}}}
\newtheorem{corollary}[theorem]{{\textsf{Corollary}}}

\newtheorem{definition}[theorem]{{\textsf{Definition}}}
\newtheorem{remark}[theorem]{{\textsf{Remark}}}
\newtheorem{example}[theorem]{{\textsf{Example}}}
\newtheorem{lemma}[theorem]{{\textsf{Lemma}}}
\newtheorem{problem}[theorem]{{\textsf{Problem}}}
\newtheorem{question}[theorem]{{\textsf{Question}}}

\newcommand{\Sp}{\mathbb{S}}

\newcommand\blfootnote[1]{%
  \begingroup
  \renewcommand\thefootnote{}\footnote{#1}%
  \addtocounter{footnote}{-1}%
  \endgroup
}

\begin{document}
\title{Crystallizations Through the Lens of Involutions}

\author{Anshu Agarwal$^{1}$, Nafaa Chbili$^2$, and Raju Kumar Gupta$^{3,*}$}
\date{}
\maketitle
\vspace{-10mm}
\begin{center}

\noindent {\small Department of Mathematics, IIT Delhi, Hauz Khas, New Delhi 110016$^1$.}

\noindent {\small Department of Mathematical Sciences, UAE University, Al Ain,  15551, UAE$^2$.}

\noindent {\small Mathematical Institute, Slovak Academy of Sciences, Bratislava, 81438$^{3}$.}

\noindent {\small {\em E-mail addresses:} \url{maz228084@iitd.ac.in} (A. Agarwal), 
\url{nafaachbili@uaeu.ac.ae} (N. Chbili) \url{raju.gupta@mat.savba.sk,rajukrg3217@gmail.com} (R. K. Gupta).}

\medskip

\date{\today}
\end{center}
\blfootnote{$^{*}$Corresponding author}
\hrule

\begin{abstract}
A gem is a finite $(n+1)$-regular graph properly edge-colored with $n+1$ colors that represents a closed PL $n$-manifold. A crystallization is a gem that remains connected after deleting all edges of any one color. With every such regular colored graph $\Gamma$, we associate the color group $G_\Gamma$, generated by the fixed-point-free involutions determined by its color classes. When $\Gamma$ is connected, $G_\Gamma$ acts transitively on $V(\Gamma)$, so $|G_\Gamma|\geq |V(\Gamma)|$. Equality holds  when the action is regular, or equivalently, when $\Gamma$ is color-preserving isomorphic to a colored Cayley graph. We call a gem (resp. crystallization)  satisfying this equality a Cayley gem (resp. Cayley crystallization).

We study the algebraic and topological structures of Cayley crystallizations. We prove that a Cayley gem of a sphere with pairwise distinct color involutions gives a finite Coxeter system. When two color involutions coincide, the represented complex is a suspension. In particular, a crystallization with two equal color involutions represents a sphere.

Using finite Coxeter systems, residue relations, and the structure of the color involutions, we classify all connected closed PL manifolds of dimension $n\geq2$ admitting Cayley crystallizations. In dimension $2$, these are the closed orientable surfaces and $\mathbb{R}P^2$. For $n\geq3$, the list consists of $\Sp^n$, $\mathbb{R}P^n$, $(\Sp^1)^n$, and, when $n=3$, the closed orientable hyperbolic $3$-manifold associated with the tetrahedral Coxeter group $C(5,5;2,2;3,3)$.

\end{abstract}

\noindent {\small {\em MSC 2020\,:}  Primary 05E18; Secondary 05C25, 20F55, 05E45, 57Q15.
	

\section{Introduction}

Every closed connected PL $n$-manifold admits a colored triangulation whose dual is an $(n+1)$-regular edge-colored graph. This graph is called a \emph{gem} of the manifold. A gem is called a \emph{crystallization} if the corresponding colored triangulation is contracted, which means that it has exactly one vertex of each color. The classical result of Pezzana \cite{Pezzana1974} states that every closed connected PL $n$-manifold admits a crystallization. Crystallizations allow us to study PL manifolds and their topological invariants through the combinatorics of finite edge-colored graphs.

Ferri and Gagliardi  in \cite{fg82i} proved that any two crystallizations of the same PL manifold are related by a finite sequence of graph moves. Gagliardi gave a method to obtain a presentation of the fundamental group of a closed PL manifold from a crystallization in \cite{Gagliardi1979FundamentalGroup}. In \cite{BasakDatta2014}, Basak and Datta used presentations of fundamental groups to construct crystallizations of several closed $3$-manifolds, including families of lens spaces. Crystallizations are important for finding the minimum number of top-dimensional simplices in contracted triangulations of PL manifolds (see  \cite{CavicchioliSpaggiari2007,BasakDatta2014,BasakSpreer2016}). They have also been used to compile catalogues of PL manifolds in dimensions $3$ and $4$ (cf. \cite{Bandieri2009,CasaliCristofori2015}).

An important invariant arising from crystallization theory is the \emph{regular genus}, introduced by Gagliardi \cite{Gagliardi1981}. The {\em regular genus} $\mathcal{G}(M)$ of a closed connected orientable PL manifold $M$ is the least genus of an orientable surface into which a gem of $M$ admits a regular embedding. For a non-orientable $M$, it is half the least genus of a non-orientable surface admitting such an embedding. The regular genus extends the notions of usual genus for orientable surfaces and the Heegaard genus for closed orientable $3$-manifolds \cite{Gagliardi1981}. In \cite[Theorem~1]{FerriGagliardi1982}, the authors proved that $\mathcal{G}(M)=0$ if and only if $M$ is PL homeomorphic to the $n$-sphere . In dimension $3$, the rank of the fundamental group gives a lower bound for the regular genus \cite[Proposition~4.2]{cc23}. In dimension $4$, Basak and Casali obtained a lower bound in terms of the rank and the Euler characteristic \cite[Theorem~1]{BasakCasali}.

Additional conditions on the regular edge-colored graph can give information about the manifold. For example, in \cite{CasaliGrasselli1991}, the authors proved that the $3$-manifolds represented by their class of $2$-symmetric crystallizations are double covers of $\Sp^3$ branched over links. These crystallizations have a symmetry of order two that exchanges the four colors in pairs. In dimension $4$, a crystallization is called simple if keeping any three colors gives a connected graph. Authors in \cite{CasaliCristoforiGagliardi2016} proved that a closed simply connected PL $4$-manifold $M$ admits a simple crystallization if and only if its gem-complexity is $3\beta_2(M)$.

The edge coloring of a regular graph gives a way to associate a group with the graph. Let $\Gamma$ be an $(n+1)$-regular edge-colored graph. For each color $i$, let $\tau_i$ be the permutation that sends each vertex to its neighbor along the edge of color $i$. Each $\tau_i$ is a fixed-point-free involution. We call $G_\Gamma=\langle\tau_0,\ldots,\tau_n\rangle$, the \emph{color group} of $\Gamma$. Bracho and Montejano in \cite[Section~5]{BrachoMontejano1987} described such a group action in which a sequence of colors sends each vertex to the endpoint of the corresponding walk. The permutations arising from this action are exactly the elements of $G_\Gamma$. When $\Gamma$ is connected, any two vertices can be joined by a colored walk. Thus, $G_\Gamma$ acts transitively on $V(\Gamma)$ implying $|G_\Gamma|\geq |V(\Gamma)|$. Equality holds exactly when this action is regular, or equivalently, when there is a color-preserving isomorphism between $\Gamma$ and $\operatorname{Cay}(G_\Gamma;\tau_0,\ldots,\tau_n)$. This connection between regularity and Cayley graphs appears in Vince's work on regular combinatorial maps \cite{Vince1983Regular}. We call a gem satisfying these equivalent conditions a \emph{Cayley gem}. A \emph{Cayley crystallization} is a contracted Cayley gem.
In this article, we study how the Cayley condition on a crystallization restricts the topology of the manifold it represents.

\begin{problem}\label{prob:cayley-crystallization}
For each $n\geq2$, which closed connected PL $n$-manifolds admit a Cayley crystallization?
\end{problem}

In this article, we give a complete answer to the above question. We show that if a Cayley gem of $\Sp^n$ has pairwise distinct color involutions, then its color group, together with these involutions, forms a finite Coxeter system. For $n\geq3$, we use this result and the classification of finite Coxeter systems to prove the following main theorem.

\begin{theorem}[Main Result]\label{thm:main result}
Let $M$ be a connected closed PL $n$-manifold, where $n\geq2$. Then $M$ admits a Cayley crystallization if and only if one of the following holds.
\begin{enumerate}[(i)]
\item $n=2$, and either $M$ is orientable or $M\cong\mathbb{R}P^2$.
\item $n\geq3$, and $M$ is PL homeomorphic to $\Sp^n$, $\mathbb{R}P^n$, $\mathbb T^n=(\Sp^1)^n$, or, when $n=3$, to the closed orientable hyperbolic $3$-manifold $M_1$  associated with the tetrahedral Coxeter group $C(5,5;2,2;3,3)$.
\end{enumerate}
\end{theorem}

The organization of the article is as follows. In Section~2, we recall the basic definitions and establish some properties of color groups. In Section~3, we relate Cayley gems of spheres to finite Coxeter systems and study crystallizations with repeated color involutions. In Section~4, we identify the crystallizations of real projective spaces and tori as Cayley graphs. In Section~5, we prove the main classification result. In Section~6, we give some interesting questions for further study.

\section{Preliminaries}

A multigraph $\Gamma=(V(\Gamma),E(\Gamma))$ is a finite connected graph that may have multiple edges but no loops, where $V(\Gamma)$ and $E(\Gamma)$ denote the sets of vertices and edges, respectively. 
 
A graph is called {\it $(n+1)$-regular} if every vertex is incident with exactly $n+1$ edges. Let $\Gamma=(V(\Gamma),E(\Gamma))$ be an $(n+1)$-regular multigraph and let $\Delta_n=\{0,1,\dots,n\}$. A {\it proper edge coloring} of $\Gamma$ is a map $\gamma:E(\Gamma)\to\Delta_n$ such that $\gamma(e)\neq\gamma(f)$ whenever the edges $e$ and $f$ have a common endpoint. The pair $(\Gamma,\gamma)$ is called a {\it $(n+1)$-regular colored graph}, and the elements of $\Delta_n$ are called {\it colors}. Throughout this article, we write $\Gamma$ for the colored graph $(\Gamma,\gamma)$ when the coloring is understood. The integer $|V(\Gamma)|$ is called the {\it order} of $(\Gamma,\gamma)$. We use $|.|$ for denoting the cardinality of a set and $\|.\|$ to denote the geometric realization of a simplicial cell complex. Two vertices are said to be {\it $i$-adjacent} if they are joined by an edge of color $i$.

Since $\Gamma$ is $(n+1)$-regular and $\gamma$ is a proper edge coloring with exactly $n+1$ colors, every vertex of $\Gamma$ is incident with exactly one edge of each color. Consequently, for every $i\in\Delta_n$, the set of edges of color $i$ forms a perfect matching of $V(\Gamma)$. In particular, the order of $\Gamma$ is even. We shall therefore write $|V(\Gamma)|=2p$ for some $p\geq 1$. It follows that $\Gamma$ contains exactly $p$ edges of each color $i\in\Delta_n$.

For any subset $B\subseteq\Delta_n$, let $\Gamma_B$ denote the spanning subgraph of $\Gamma$ having vertex set $V(\Gamma)$ and edge set $\gamma^{-1}(B)$. If $|B|=k$, then $\Gamma_B$ is a $k$-regular colored graph with the coloring induced by $\gamma$. The connected components of $\Gamma_B$ are called the $B$-residues of $(\Gamma,\gamma)$. The number of connected components of $\Gamma_B$ is denoted by $g_B$. If $B=\{i_1,\dots,i_k\}$, we shall also write $g_{i_1\cdots i_k}$ instead of $g_B$. For $B=\{i,j\}$, every vertex of $\Gamma_B$ has degree two. Hence $\Gamma_{\{i,j\}}$ is a disjoint union of cycles whose edges alternate between the colors $i$ and $j$. In particular, every $\{i,j\}$-colored residue is an even cycle. For $i\in\Delta_n$, we use the notation $\widehat{i}=\Delta_n\setminus\{i\}$ and write $\Gamma_{\widehat{i}}=\Gamma_{\Delta_n\setminus\{i\}}$. An $(n+1)$-regular colored graph $(\Gamma,\gamma)$ is called contracted if $\Gamma_{\widehat{i}}$ is connected for every $i\in\Delta_n$. Equivalently, $(\Gamma,\gamma)$ is contracted if $g_{\widehat{i}}=1$ for every $i\in\Delta_n$.

Let $(\Gamma,\gamma)$ and $(\bar{\Gamma},\bar{\gamma})$ be two  $(n+1)$-regular colored graphs with color sets $\Delta_n$ and $\bar{\Delta}_n$, respectively. Then $I:=(I_V,I_c):\Gamma \to \bar{\Gamma}$ is called an {\em isomorphism} if $I_V: V(\Gamma) \to V(\bar{\Gamma})$ and $I_c:\Delta_n \to \bar{\Delta}_n$ are bijective maps such that $uv$ is an edge of color $i \in \Delta_n$ if and only if $I_V(u)I_V(v)$ is an edge of color $I_c(i) \in \bar{\Delta}_n$. The graphs $(\Gamma, \gamma)$ and $(\bar{\Gamma}, \bar{\gamma})$ are then said to be {\it isomorphic}. If $\Delta_n$ and $\bar{\Delta}_n$ are same and  $I_c$ is the identity map, then $I$ is called a {\it color-preserving isomorphism}.

\subsection{Crystallizations}\label{cryst}

Each $(n+1)$-regular colored graph $(\Gamma,\gamma)$ determines an $n$-dimensional complex $\mathcal K(\Gamma)$ of simplicial cells, called the simplicial cell complex associated with $\Gamma$, as follows:
\begin{itemize}
    \item For every vertex $v\in V(\Gamma)$, take an $n$-simplex $\sigma(v)$ and label its $n+1$ vertices by the colors of $\Delta_n$.

    \item For every edge of color $i$ joining two vertices $v,w\in V(\Gamma)$, identify the $(n-1)$-faces of $\sigma(v)$ and $\sigma(w)$ opposite to the vertices labeled by $i$, so that equally labeled vertices are identified.
\end{itemize}

If the geometric realization $\|\mathcal K(\Gamma)\|$ is PL-homeomorphic to a PL $n$-manifold $M$, then $(\Gamma, \gamma)$ is referred to as a \textit{gem (graph encoded manifold)} of $ M $, or, simply, it is said that $(\Gamma, \gamma)$ represents $M$. If, in addition, $(\Gamma,\gamma)$ is contracted, then it is called a {\it crystallization} of $M$. In both cases, $\mathcal K(\Gamma)$ is a pseudo-triangulation of $M$. Taking into account the vertex labeling induced by the coloring $\gamma$, $\mathcal K(\Gamma)$ is also called a {\it colored triangulation} of $M$. If $(\Gamma,\gamma)$ is a crystallization of a PL $n$-manifold $M$, then $\mathcal K(\Gamma)$ has exactly $n+1$ vertices, one for each color in $\Delta_n$. Thus, $\mathcal K(\Gamma)$ is a contracted pseudo-triangulation of $M$. Conversely, if $K$ is a contracted colored pseudo-triangulation of $M$, then its dual colored graph $\Lambda(K)$ gives rise to a crystallization of $M$. 

The $(n-1)$-face of $\sigma(v)$ in $\mathcal K(\Gamma)$ that misses $i$-colored vertex, is called the {\it $i$-colored} face of $\sigma(v)$, for $v\in V(\Gamma)$. The {\it disjoint star} of \(\sigma \in \mathcal{K}(\Gamma)\) is a simplicial cell complex that consists of all the \(n\)-simplices of \(\mathcal{K}(\Gamma)\) that contain \(\sigma\), with re-identification of only their \((n-1)\)-faces containing \(\sigma\) as in \(\mathcal{K}(\Gamma)\). The {\it disjoint link} of \(\sigma \in \mathcal{K}(\Gamma)\) is the subcomplex of its disjoint star generated by the simplices that do not intersect $\sigma$. From the construction above, it can be easily seen that for any subset \(\mathcal{C} \subset \Delta_n\) with cardinality \(k+1\), \(\mathcal{K}(\Gamma)\) has as many \( k \)-simplices with vertices labeled by \(\mathcal{C}\) as there are connected components of \(\Gamma_{\Delta_n \setminus \mathcal{C}}\) \cite{FerriGagliardiGrasselli1986}. Specifically, each component of the \((n-k)\)-regular colored subgraph induced by the colors from \(\Delta_n \setminus \mathcal{C}\) corresponds to the disjoint link of a \( k \)-simplex with vertices labeled by \(\mathcal{C}\). Unless otherwise stated, all maps and spaces are cosidered in PL category in this article (\cite{rs72}).

Every closed \(n\)-manifold \(M\) is known to admit a gem. From a gem, a crystallization of \(M\) can be easily obtained through certain combinatorial moves (see \cite{ fg82i, FerriGagliardiGrasselli1986} for more details). Furthermore, it is well established in the literature that a gem of a closed manifold \(M\) is bipartite if and only if \(M\) is orientable. 
For $3$-manifolds, we have the following characterization of $4$-regular colored graphs.

\begin{proposition}[\normalfont\cite{Gagliardi1979}]\label{Gagliardi-3-dimension} 
Let $(\Gamma,\gamma)$ be a contracted $4$-regular colored graph with $2p$ vertices and color set
$\{0,1,2,3\}.$ Then $(\Gamma,\gamma)$ is a crystallization of a closed $3$-manifold if and only if the following conditions hold:
\begin{enumerate}
\item[(i)] 
$g_{ij}=g_{kl}$ for every partition
$\{i,j,k,l\}=\{0,1,2,3\};$
\item[(ii)]
$g_{01}+g_{02}+g_{03}=p+2.$
\end{enumerate}
\end{proposition}

\subsection{Color group and Cayley crystallization}
\label{sec:color-groups}

In this section, we associate a permutation group $G_\Gamma$, called {\it color group}, with every regular colored graph $\Gamma$ and describe the residues of the graph in terms of the orbits of subgroups of $G_\Gamma$.  We also give some examples and discuss the general bounds for the order of $G_\Gamma$.

\begin{definition}\label{def:color-group}
{\rm Let $(\Gamma,\gamma)$ be an $(n+1)$-regular colored graph with color set $\Delta_n=\{0,\ldots,n\}$ and
$|V(\Gamma)|=2p$. For each $i\in\Delta_n$, define a permutation
$\tau_i$ of $V(\Gamma)$ by $ \tau_i(v)=w$ if $v$ and $w$ are joined by an edge of color $i$.
Since the graph has no loops, $\tau_i(v)\neq v$.
Thus we have $\tau_i^2=1$ and $\tau_i$ is a fixed-point-free involution.

We call $\tau_i$ the {\em color involution}
corresponding to color $i$. The group
$$G_\Gamma=\langle\tau_0,\ldots,\tau_n\rangle
\leq \operatorname{Sym}(V(\Gamma))$$
is called the {\em color group} of $\Gamma$.}
\end{definition}

After labelling the vertices by $1,\ldots,2p$, we consider $G_\Gamma$ as a subgroup of symmetric group on $2p$ vertices, $S_{2p}$. Note that $G_{\Gamma}$ acts on $V(\Gamma)$ as a left group action, i.e., $\tau.v=\tau(v)$ for $\tau\in  G_{\Gamma}$ and $v\in V(\Gamma)$.
Different colors may give the same involution. If $\tau_i=\tau_j$, then every edge
of color $i$ has a parallel edge of color $j$.

For $I\subseteq\Delta_n$, let $G_I=\langle\tau_i:i\in I\rangle.$
Recall that $\Gamma_I$ is the subgraph obtained
by taking only the colors in $I$, and $g_I$
is its number of connected components.

\begin{proposition}\label{prop:residues-orbits}
The vertex sets of the connected components of
$\Gamma_I$ are the orbits of the action of $G_I$ on
$V(\Gamma)$. Consequently, $g_I=\text{number of orbits of the action of $G_I$ on $V(\Gamma)$}.$ In particular, $\Gamma$ is connected if and only if $G_\Gamma$ acts transitively on $V(\Gamma)$.
\end{proposition}

\begin{proof}
Suppose that $v$ and $w$ belong to the same
connected component of $\Gamma_I$. Choose a path
from $v$ to $w$ whose successive edge colors
are $i_1,\ldots,i_r$, where each $i_j\in I$.
Following this path gives $w=\tau_{i_r}\cdots\tau_{i_1}(v).$
Thus $v$ and $w$ belong to the same $G_I$-orbit.

Conversely, suppose that $w=g(v)$ for some
$g\in G_I$. Write $g$ as a product of color
involutions whose colors belong to $I$.
Applying these involutions gives a walk from
$v$ to $w$ in $\Gamma_I$. Hence $v$ and $w$
belong to the same connected component.
Taking $I=\Delta_n$ gives the last statement.
\end{proof}

Define $(G_\Gamma)_v=\{g\in G_\Gamma:g(v)=v\}$
as the stabilizer of $v\in V(\Gamma)$. Then we have the following.
\begin{proposition}\label{prop:color-group-order}

Let $n\ge 2$ and let $\Gamma$ be an $(n+1)$-regular edge-colored graph and $|V(\Gamma)|=2p$. Then $|G_\Gamma|\geq 2p.$ In particular, for every $v\in V(\Gamma)$, $|G_\Gamma|=2p\,|(G_\Gamma)_v|$.
\end{proposition}

\begin{proof}
By \Cref{prop:residues-orbits}, the orbit
of $v$ under $G_\Gamma$ is all of $V(\Gamma)$.
The orbit--stabilizer theorem  gives
$|G_\Gamma|=|G_\Gamma (v)|\,|(G_\Gamma)_v|=2p\,|(G_\Gamma)_v|.$ Since the stabilizer contains the identity, its order is at least one. Hence
$|G_\Gamma|\geq2p$.
\end{proof}

Recall that a group action which is both transitive and free is called a {\it regular group action}. A {\it free group action} of group $G$ on a set $X$ is an action such that if $g.x=x$, then $g=e$ (identity of the group $G$) for $x\in X$ and $g\in G$. A {\it transitive action} is an action such that for any two elements $x$ and $y$ there exists $g\in G$ that satisfies $g.x=y$. 
\begin{corollary}\label{cor:group-order-gap}
Let $n\ge 2$ and let $\Gamma$ be a connected $(n+1)$-regular colored graph with $|V(\Gamma)|=2p$. If the action of $G_\Gamma$ on $V(\Gamma)$ is not regular, then $|G_\Gamma|\geq 4p.$
\end{corollary}

\begin{proof}
Since $\Gamma$ is connected, $G_\Gamma$ acts transitively on $V(\Gamma)$. As the action is not regular, the stabilizer $(G_\Gamma)_v$ of a vertex $v$ is nontrivial, so $|(G_\Gamma)_v|\geq 2$. By Proposition~\ref{prop:color-group-order},
$|G_\Gamma|=2p\,|(G_\Gamma)_v|\geq 4p.$
\end{proof}

\begin{remark}
    {\rm If $\Gamma$ is a crystallization of a connected closed $n$-manifold $M$, then  $p-1\geq k(M)$, where $k(M)$ is the gem-complexity of $M$. Therefore, $|G_\Gamma|\geq2p\geq2k(M)+2.$}
\end{remark}

We now consider the case in which the lower bound $|G_\Gamma|\geq|V(\Gamma)|$ is attained. Let $G$ be a group such that the set of involutions $\{g_0,g_1,\dots,g_n\}$ generate $G$. Then we denote its corresponding $(n+1)$-regular colored Cayley graph by $\operatorname{Cay}(G;g_0, g_1,\ldots,g_n)$. In this graph, vertices correspond to the elements of the group $G$ and two vertices $g$ and $g'$ are joined by an edge of color $i$ if $g=g'g_i$ for $i\in \Delta_n$. If two involutions $g_i$ and $g_j$ are same, then $\operatorname{Cay}(G;g_0, g_1,\ldots,g_n)$ is a multigraph with parallel $i$- and $j$-colored edges.

\begin{proposition}\label{prop:equality-regular-action}
Let $n\ge 2$ and let $\Gamma$ be a connected
$(n+1)$-regular colored graph. The following statements
are equivalent.
\begin{enumerate}[(i)]
\item $|G_\Gamma|=|V(\Gamma)|$.

\item The action of $G_\Gamma$ on $V(\Gamma)$
is regular.

\item $\Gamma\cong
\operatorname{Cay}(G_\Gamma;\tau_0,\ldots,\tau_n).$
\end{enumerate}
 
\end{proposition}

\begin{proof}
Since $\Gamma$ is connected, the action of $G_\Gamma$ is transitive. By Proposition~\ref{prop:color-group-order},
$|G_\Gamma|=|V(\Gamma)|$ if and only if the stabilizer of a vertex is trivial. For a transitive action, this is
equivalent to regularity. Thus $(i)$ and $(ii)$ are equivalent.

Suppose that $(ii)$ holds. Fix a vertex $v_0\in V(\Gamma)$ and define $\phi:G_\Gamma\longrightarrow V(\Gamma),\phi(g)=g^{-1}(v_0).$ Since the action is regular, $\phi$ is a bijection.  Since $\tau_i^{-1}=\tau_i$, we have
$\phi(g\tau_i)=(g\tau_i)^{-1}(v_0)=\tau_i g^{-1}(v_0)=\tau_i(\phi(g)).$ Thus $\phi(g)$ and $\phi(g\tau_i)$ are joined by an edge of color $i$. Therefore $\phi$ is an 
isomorphism from $\operatorname{Cay}(G_\Gamma;\tau_0,\ldots,\tau_n)$ to $\Gamma$. Suppose that $(iii)$ holds. Since
$|V(\Gamma)|=|G_\Gamma|$, $(i)$ holds. This completes the proof.
\end{proof}

Note that Cayley groups admit right group action, while $G_{\Gamma}$ acts on $V(\Gamma)$ as a left group action.  
\begin{definition}
{\rm A gem (respectively, a crystallization) of an $n$-manifold satisfying one of the equivalent
conditions of \Cref{prop:equality-regular-action} is called a
\emph{Cayley gem} (respectively, a \emph{Cayley crystallization}).}
\end{definition}

\begin{proposition}\label{prop:residues-cosets}
Suppose that $\Gamma$ is a Cayley gem. Then for $I\subseteq\Delta_n$, the components of $\Gamma_I$ correspond to the left cosets of $G_I$ in $G_\Gamma$ and $g_I=[G_\Gamma:G_I]=\frac{|G_\Gamma|}{|G_I|}.$
Moreover, every component is  
isomorphic to $\operatorname{Cay}(G_I;(\tau_i)_{i\in I})$.
\end{proposition}

\begin{proof}
By \Cref{prop:equality-regular-action}, we identify $V(\Gamma)$ with $G_\Gamma$ so that the color-$i$ involution sends $g$ to $g\tau_i$. Thus the $G_I$-orbit of $g$ is the left coset $gG_I$. By \Cref{prop:residues-orbits}, this is the vertex set of the component of $\Gamma_I$ containing $g$. Counting the left cosets gives the formula for $g_I$.

The map $h\mapsto gh$ from $G_I$ to $gG_I$ is a bijection. It preserves every edge color because it sends $h,h\tau_i$ to $gh,gh\tau_i$. Hence the component with vertex
set $gG_I$ is isomorphic, as a colored graph, to
$\operatorname{Cay}(G_I;(\tau_i)_{i\in I})$.
\end{proof}

\begin{corollary}\label{cor:bicolored-cosets}
Let $\Gamma$ be a Cayley gem with
$|V(\Gamma)|=2p$. For distinct colors
$i,j$, let $m_{ij}=\operatorname{ord}(\tau_i\tau_j)$. Then each connected component of $\Gamma_{\{i,j\}}$ has $2m_{ij}$ vertices, and
$g_{ij}=\frac{p}{m_{ij}}.$
\end{corollary}

\begin{proof}
Since every vertex has one edge of each color,
each connected component of $\Gamma_{\{i,j\}}$
is a cycle whose edge colors alternate between
$i$ and $j$. Suppose that the component containing $g$ has $2r$ vertices.
 By starting at $g$ and following first an edge of color $i$ and then an edge of color $j$, we return to $g$ after $r$ pairs of steps. Each pair of steps sends $g$ to
$g\tau_i\tau_j$. Thus $g(\tau_i\tau_j)^r=g.$
Since the action is regular, the first return to
$g$ occurs when $(\tau_i\tau_j)^r=1$. Therefore
$r=\operatorname{ord}(\tau_i\tau_j)=m_{ij}$.
Thus each component has $2m_{ij}$ vertices.
Since the components partition the $2p$ vertices
of $\Gamma$, $g_{ij}=\frac{2p}{2m_{ij}}=\frac{p}{m_{ij}}.$
\end{proof}

The next lemma gives a converse construction. It describes when a collection of fixed-point-free involutions determines a contracted colored graph.

\begin{lemma}\label{lem:involutions-to-contracted-graph}
Let $X$ be a set of $2p$ elements, and let
$\tau_0,\ldots,\tau_n\in\operatorname{Sym}(X)$ be
fixed-point-free involutions. Define a colored multigraph
$(\Gamma,\gamma)$ with vertex set $X$ and color set
$\Delta_n=\{0,\ldots,n\}$ by joining $x$ to $\tau_i(x)$ with an edge of color $i$ for each $x\in X$ and $i\in\Delta_n$. If two involutions are equal, the corresponding edges are parallel and have different colors. Then $(\Gamma,\gamma)$ is an $(n+1)$-regular colored graph. Moreover, $\Gamma$ is contracted  if and only if, for every $i\in\Delta_n$, the subgroup $G_{\widehat{i}}
=\langle\tau_j:j\in\Delta_n\setminus\{i\}\rangle
$ acts transitively on $X$.
\end{lemma}

\begin{proof}
Each $\tau_i$ pairs the elements of $X$ because it is a fixed-point-free involution. Thus every vertex is incident to exactly one edge of each color, so $\Gamma$ is $(n+1)$-regular and its edge coloring is proper.

Fix $i\in\Delta_n$. Two vertices lie in the same connected component of $\Gamma_{\widehat{i}}$ when a path using colors other than $i$ joins them. Following such a path, we get a product of involutions $\tau_j$ with $j\neq i$. Thus the connected components of $\Gamma_{\widehat{i}}$ are the orbits of $G_{\widehat{i}}$ on $X$. Therefore $\Gamma_{\widehat{i}}$ is connected if and only if $G_{\widehat{i}}$ acts transitively on $X$. 
\end{proof}

The following examples illustrate the role of vertex stabilizers in the order of the color group. In the first example, the action is regular and the order of the color group equals the number of vertices. In the second, a non-trivial vertex stabilizer makes the order of the color group larger than the number of vertices.

\begin{example}\label{ex:RP3-and-klein}
\rm{
Consider first the crystallization $(\Gamma,\gamma)$ of $\mathbb{R}P^3$ shown in Figure~\ref{fig:RP3}. Its vertex set is
$V(\Gamma)=\{a_1,a_2,b_1,b_2,c_1,c_2,d_1,d_2\},$
and its color set is $\Delta_3=\{0,1,2,3\}$.

\begin{figure}[ht]
\centering
\tikzstyle{ver}=[]
\tikzstyle{vert}=[circle, draw, fill=black, inner sep=0pt, minimum width=2pt]
\tikzstyle{vertw}=[circle, draw, fill=white, inner sep=0pt, minimum width=3pt]
\tikzstyle{edge}=[draw, thick]

\begin{tikzpicture}[scale=0.5]
\begin{scope}[shift={(-15,0)}]
\node[vert] (c1) at (-10,0) {};
\node[vertw] (d2) at (-10,4) {};
\node[vert] (c2) at (-4,4) {};
\node[vertw] (d1) at (-4,0) {};

\node at (-10.3,-0.3) {$c_1$};
\node at (-10.3,4.3) {$d_2$};
\node at (-4.3,4.3) {$c_2$};
\node at (-4.3,-0.3) {$d_1$};

\path[edge] (c1)--(d2)--(c2)--(d1)--(c1);

\foreach \y in {0.6,1.2,1.8,2.4,3.0,3.6}{
  \node[vert] at (-10,\y) {};
  \node[vert] at (-4,\y) {};
}

\node[vertw] (a1) at (-8,1) {};
\node[vert]  (b1) at (-6,1) {};
\node[vert]  (b2) at (-8,3) {};
\node[vertw] (a2) at (-6,3) {};

\node at (-7.5,1.25) {$a_1$};
\node at (-6.3,1.4) {$b_1$};
\node at (-7.6,2.65) {$b_2$};
\node at (-6.4,2.7) {$a_2$};

\path[edge] (a1)--(b1)--(a2)--(b2)--(a1);

\foreach \y in {1.5,2.0,2.5}{
  \node[vert] at (-6,\y) {};
  \node[vert] at (-8,\y) {};
}

\path[edge,dashed] (a1)--(c1);
\path[edge,dashed] (b1)--(d1);
\path[edge,dashed] (b2)--(d2);
\path[edge,dashed] (a2)--(c2);

\draw[line width=1pt, line cap=round,
dash pattern=on 0pt off 2.0\pgflinewidth]
plot [smooth,tension=1.0] coordinates{(a1) (-5.2,1.0) (c2)};

\draw[line width=1pt, line cap=round,
dash pattern=on 0pt off 2.0\pgflinewidth]
plot [smooth,tension=1.0] coordinates{(b1) (-5.2,3.0) (d2)};

\draw[line width=1pt, line cap=round,
dash pattern=on 0pt off 2.0\pgflinewidth]
plot [smooth,tension=1.0] coordinates{(a2) (-8.5,3.0) (c1)};

\draw[line width=1pt, line cap=round,
dash pattern=on 0pt off 2.0\pgflinewidth]
plot [smooth,tension=1.0] coordinates{(b2) (-8.5,0.9) (d1)};
\end{scope}

\begin{scope}[shift={(-10,0)}]
\node[vert] (p1) at (-20,4) {};
\node[vert] (q1) at (-18,4) {};
\node[vert] (p2) at (-20,2.8) {};
\node[vert] (q2) at (-18,2.8) {};
\node[vert] (p3) at (-20,1.3) {};
\node[vert] (q3) at (-18,1.3) {};
\node[vert] (p4) at (-20,0) {};
\node[vert] (q4) at (-18,0) {};

\path[edge] (p1) -- (q1);
\path[edge,dashed] (p2) -- (q2);
\path[edge] (p3) -- (q3);
\path[edge,dotted] (p4) -- (q4);

\foreach \y in {-19.5,-19.0,-18.5}{
  \node[vert] at (\y,1.3) {};
}

\node at (-19,4.4) {$0$};
\node at (-19,3.2) {$1$};
\node at (-19,1.7) {$2$};
\node at (-19,0.5) {$3$};
\end{scope}
\end{tikzpicture}
\caption{An $8$-vertex crystallization of $\mathbb{R}P^3$.}
\label{fig:RP3}
\end{figure}
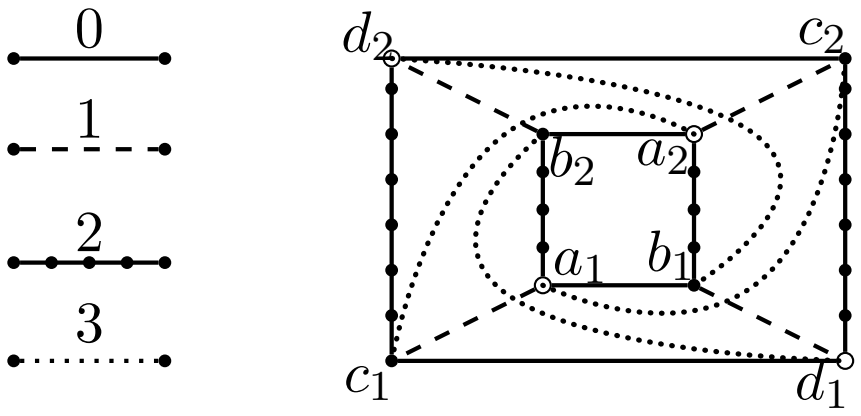

The involutions determined by the four colors are
$$
\begin{aligned}
\tau_0 &= (a_1\,b_1)(a_2\,b_2)(c_1\,d_1)(c_2\,d_2),\\
\tau_1 &= (a_1\,c_1)(b_1\,d_1)(a_2\,c_2)(b_2\,d_2),\\
\tau_2 &= (a_1\,b_2)(a_2\,b_1)(c_2\,d_1)(c_1\,d_2),\\
\tau_3 &= (a_1\,c_2)(b_1\,d_2)(a_2\,c_1)(b_2\,d_1).
\end{aligned}
$$
Let $G_\Gamma=\langle\tau_0,\tau_1,\tau_2,\tau_3\rangle.$ We observe that the four involutions commute pairwise and that $\tau_3=\tau_0\tau_1\tau_2$. Therefore, $G_\Gamma=\langle\tau_0,\tau_1,\tau_2\rangle$.
Since $\tau_0,\tau_1,\tau_2$ are commuting involutions, every element of $G_\Gamma$ has the form $\tau_0^{\varepsilon_0}\tau_1^{\varepsilon_1}\tau_2^{\varepsilon_2},\varepsilon_0,\varepsilon_1,\varepsilon_2\in\{0,1\}.$
Thus $|G_\Gamma|\leq 2^3=8$. On the other hand, the eight elements $1, \tau_0,\tau_1,\tau_2,
\tau_0\tau_1, \tau_0\tau_2,\tau_1\tau_2,\tau_0\tau_1\tau_2$
send $a_1$ to $
a_1, b_1, c_1, b_2,d_1,a_2, d_2, c_2.$
These are the eight distinct vertices of $\Gamma$. Therefore the eight group elements above are distinct, and $|G_\Gamma|\geq 8$. It follows that $|G_\Gamma|=8$. Since $|V(\Gamma)|=8$, we have $|G_\Gamma|=|V(\Gamma)|$. Therefore the action of $G_\Gamma$ on $V(\Gamma)$ is regular.

\medskip

Now consider the $3$-colored crystallization $\Gamma'$ of the Klein bottle shown in Figure~\ref{fig:klein-crystallization}. Its vertex
set is $V(\Gamma')=\{1,2,3,4,5,6\}$.

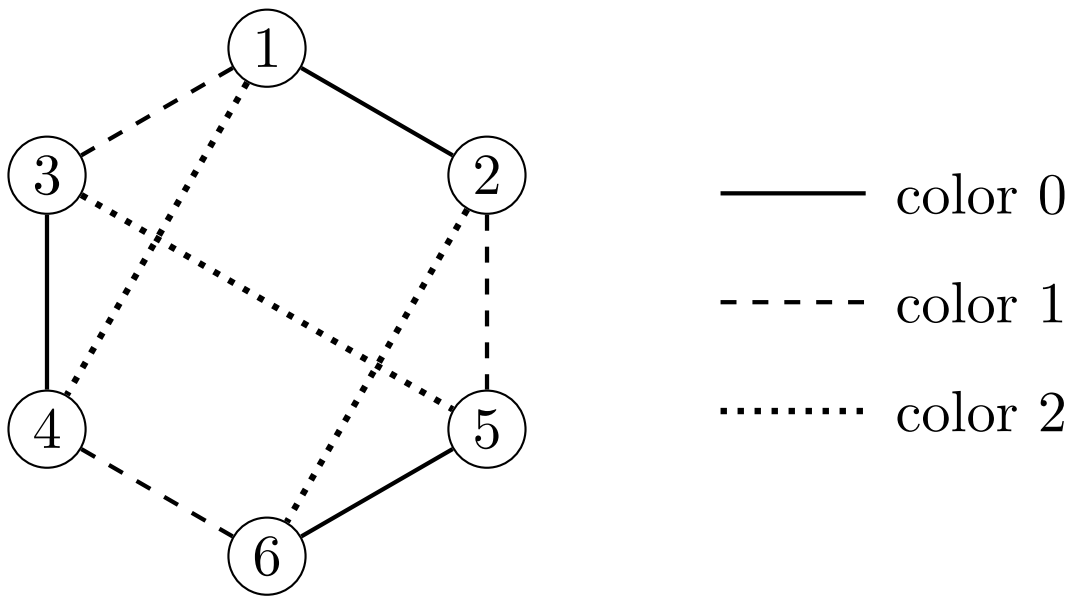
\begin{figure}[ht]
\centering
\begin{tikzpicture}[
scale=1.2,
every node/.style={circle,draw,inner sep=2pt}
]
\node (1) at (90:1.4) {$1$};
\node (2) at (30:1.4) {$2$};
\node (3) at (150:1.4) {$3$};
\node (4) at (-150:1.4) {$4$};
\node (5) at (-30:1.4) {$5$};
\node (6) at (-90:1.4) {$6$};

\draw[thick] (1)--(2);
\draw[thick] (3)--(4);
\draw[thick] (5)--(6);

\draw[dashed,thick] (1)--(3);
\draw[dashed,thick] (2)--(5);
\draw[dashed,thick] (4)--(6);

\draw[dotted,very thick] (1)--(4);
\draw[dotted,very thick] (2)--(6);
\draw[dotted,very thick] (3)--(5);

\begin{scope}[shift={(2.5,0)}]
\draw[thick] (0,0.6)--(0.8,0.6);
\node[draw=none,rectangle,anchor=west] at (0.9,0.6) {color $0$};

\draw[dashed,thick] (0,0)--(0.8,0);
\node[draw=none,rectangle,anchor=west] at (0.9,0) {color $1$};

\draw[dotted,very thick] (0,-0.6)--(0.8,-0.6);
\node[draw=none,rectangle,anchor=west] at (0.9,-0.6) {color $2$};
\end{scope}
\end{tikzpicture}
\caption{A $6$-vertex crystallization of the Klein bottle.}
\label{fig:klein-crystallization}
\end{figure}

From the figure,  the color involutions are
$$
\begin{aligned}
\tau_0&=(1\,2)(3\,4)(5\,6),\\
\tau_1&=(1\,3)(2\,5)(4\,6),\\
\tau_2&=(1\,4)(2\,6)(3\,5).
\end{aligned}
$$
We consider the group $G_{\Gamma'}=\langle\tau_0,\tau_1,\tau_2\rangle.
$ Since $\Gamma'$ is connected, $G_{\Gamma'}$ acts transitively on its six vertices. Consider the element $g=\tau_2\tau_0\tau_1.$
 We find that $g=(3\,6\,5\,4).$
Thus $g\neq 1$ and $g(1)=1$. Thus a non-identity element of $G_{\Gamma'}$ fixes vertex $1$, so the stabilizer of $1$ is not trivial. Therefore the action is transitive but not regular, and
$|G_{\Gamma'}|>|V(\Gamma')|=6.$ In fact,  we calculate that $(G_{\Gamma'})_1=
\{1,\ (3\,4\,5\,6),\ (3\,5)(4\,6),\ (3\,6\,5\,4)\}.
$ Thus the stabilizer of $1$ has order $4$. Since the action is transitive on six vertices, the orbit--stabilizer theorem gives $|G_{\Gamma'}|
=|G_{\Gamma'}(1)|\cdot |(G_{\Gamma'})_1|
=6\cdot4=24.$
}
\end{example}

Let us now recall some facts about Coxeter systems.

\begin{definition}\label{defi:coxeter}
 {\rm A {\em Coxeter system} is a pair $(W,S)$, where $S=\{s_1,\ldots,s_r\}$ is a finite set of pairwise distinct involutions and 
$$
W=\left\langle s_1,\ldots,s_r\ \middle|\ (s_is_j)^{m_{ij}}=1\text{ for }1\leq i,j\leq r\right\rangle,
$$
where $m_{ii}=1$ and $m_{ij}=m_{ji}\in\{2,3,\ldots,\infty\}$ for $i\neq j$. When $m_{ij}=\infty$, no relation is imposed on $s_is_j$. The {\em rank} of $(W,S)$ is $|S|$. The group $W$ with a Coxeter system $(W, S)$ for some $S$ is called a {\em Coxeter group}.

The {\em Coxeter diagram} has vertex set $S$, and two distinct vertices $s_i$ and $s_j$ are joined by an edge labeled $m_{ij}$ whenever $m_{ij}>2$. The label $m_{ij}$ is the order of $s_i s_j$. If $W$ is finite, then $(W,S)$ is called a {\em finite Coxeter system}.} 
\end{definition}

For $T\subseteq S$, let $W_T=\langle T\rangle$. We shall use the following standard result in further classifications.

\begin{proposition}[{\cite[Theorem~4.1.6]{Davis}}]\label{thm:special-subgroups}
Let $(W,S)$ be a Coxeter system.
\begin{enumerate}[(i)]
\item For every $T\subseteq S$, the pair $(W_T,T)$ is a Coxeter system.

\item Let $(T_i)_{i\in I}$ be a family of subsets of $S$. If $T=\bigcap_{i\in I}T_i$, then $W_T=\bigcap_{i\in I}W_{T_i}$.

\item Let $T,T'\subseteq S$ and $w,w'\in W$. Then $wW_T\subseteq w'W_{T'}$ if and only if $w^{-1}w'\in W_{T'}$ and $T\subseteq T'$. Moreover, $wW_T=w'W_{T'}$ if and only if $w^{-1}w'\in W_{T'}$ and $T=T'$.
\end{enumerate}
\end{proposition}

\begin{corollary}\label{cor:proper-special-subgroup}
Let $(W,S)$ be a Coxeter system. If $T\subsetneq S$, then $W_T$ is a proper subgroup of $W$.
\end{corollary}

\begin{proof}
Since $W=W_S$, it is enough to show that $W_T\neq W_S$. Suppose, to the contrary, that $W_T=W_S$. Applying \Cref{thm:special-subgroups}(iii) with $w=w'=1$ and $T'=S$, we obtain $T=S$, contradicting $T\subsetneq S$. Therefore, $W_T\subsetneq W$.
\end{proof}

A compact tetrahedron in $\mathbb H^3$ is called a {\it hyperbolic Coxeter tetrahedron} if each of its dihedral angles is of the form $\pi/k$ for an integer $k\geq2$. We label an edge by $k$ when its dihedral angle is $\pi/k$. At each vertex, the link is a spherical triangle with angles $\pi/k_1$, $\pi/k_2$, and $\pi/k_3$, where $k_1,k_2,k_3$ are the labels of the three incident edges. Therefore, $\frac{1}{k_1}+\frac{1}{k_2}+\frac{1}{k_3}>1$.

We denote by $C(n,m;a,b;c,d)$ the {\it hyperbolic tetrahedral Coxeter group} generated by the reflections in the four faces of the tetrahedron, where $(n,m)$, $(a,b)$, and $(c,d)$ are the pairs of labels on opposite edges. For further background on Coxeter groups, their diagrams, and geometric reflection groups, we refer the reader to \cite{Davis}.

\section{Cayley gems of spheres}\label{sec:cayley-coxeter}

 In this section, we prove that a Cayley gem of a sphere with pairwise distinct color involutions gives a finite Coxeter system. We then study the case in which some color involutions coincide. These results will be used in \Cref{sec:5}.

\begin{lemma}\label{lem:cayley-coxeter-isomorphism}
Let $n\geq2$, and let $\Lambda=\operatorname{Cay}(H;\sigma_0,\ldots,\sigma_n)$ be a  Cayley gem of $\Sp^n$, where
$\sigma_0,\ldots,\sigma_n$ are pairwise distinct involutions. Define $$
W=\left\langle x_0,\ldots,x_n\ \middle|\
x_i^2=1,\ (x_ix_j)^{m_{ij}}=1\text{ for }i\neq j\right\rangle,$$ where $m_{ij}=\text{\rm {ord}}(\sigma_i\sigma_j)$. Then the map $x_i\mapsto\sigma_i$ induces an isomorphism
$\varphi:W\to H$. In particular,
$(H,\{\sigma_0,\ldots,\sigma_n\})$ is a finite Coxeter system of rank $n+1$.
\end{lemma}

\begin{proof}
Since $\sigma_i^2=1$ and
$(\sigma_i\sigma_j)^{m_{ij}}=1$ for every $i\neq j$, the elements $\sigma_i$ satisfy all the defining relations of $W$. Therefore,
the map $x_i\mapsto\sigma_i$ defines a homomorphism $\varphi:W\to H$. Since $\Lambda$ is connected, $\sigma_0,\ldots,\sigma_n$ generate $H$, and thus $\varphi$ is
surjective. It remains to prove that it is injective.

Let $w=x_{i_1}x_{i_2}\cdots x_{i_r}\in\ker\varphi$ be a word in $W$. Then $\varphi(w)=\sigma_{i_1}\sigma_{i_2}\cdots\sigma_{i_r}=1.$ Starting at the identity vertex of $\Lambda$, follow successively
the edges of colors $i_1,i_2,\ldots,i_r$. Since the final vertex is
$\sigma_{i_1}\sigma_{i_2}\cdots\sigma_{i_r}=1$, the walk returns to
its starting vertex. We denote this closed walk by $P$. Notice that
$P$ need not be simple, it may repeat vertices or edges.

Let $X$ be the dual cell complex of
$\mathcal K(\Lambda)$. Thus, $\Lambda$ is the $1$-skeleton $X^{(1)}$ of $X$, and $|X|\cong \Sp^n$. Therefore, $P$ is a loop consisting of edges in $X^{(1)}$. Let $X^{(2)}$ be the $2$-skeleton of $X$. Since $n\geq2$, the sphere
$\Sp^n$ is simply connected. Therefore,
$\pi_1(X^{(2)})\cong\pi_1(X)=1,$ and $P$ can be contracted to a point inside $X^{(2)}$.

Each dual $2$-cell of $X$ corresponds to a codimension-$2$ simplex $F$ of $\mathcal K(\Lambda)$. Let $i$ and $j$ be the two
colors missing from $F$. The $n$-simplices containing $F$ are joined successively across facets of colors $i$ and $j$. Therefore,
the boundary of the dual $2$-cell corresponding to $F$ is an $\{i,j\}$-colored cycle in $\Lambda$. By Corollary \ref{cor:bicolored-cosets}, the length of an $\{i,j\}$-colored cycle is $2m_{ij}$. The word in $W$ corresponding to the boundary of this $\{i,j\}$-colored cycle in $\Lambda$ is $(x_ix_j)^{m_{ij}}$, up to changing
the starting vertex or the direction of travel. More precisely, changing the starting vertex gives a cyclic conjugate of this word,
whereas changing the direction gives its inverse. Thus, the boundary of every $2$-cell of $X$ corresponds to one of the defining relations
of $W$.

Since $P$ is contractible in $X^{(2)}$, it can be reduced to the constant walk by finitely many retractions through 2-cells in $X^{(2)}$. 
Removing two consecutive traversals of the same edge in opposite directions deletes a factor $x_i^2$, which is trivial in $W$. Therefore, this  move does not change the represented element of $W$.
Suppose that a part $A$ of the current walk lies on the boundary of a $2$-cell in $X^{(2)}$, and let $B$ be the complementary boundary path having the same initial and final vertices as $A$. Let $a$ and $b$ be the words obtained by reading the edge colors along $A$ and $B$, respectively, and replacing every color $i$ by $x_i$. The complete boundary of the $2$-cell is $AB^{-1}$, so its word is $ab^{-1}$. This word is $(x_ix_j)^{m_{ij}}$, its inverse, or a cyclic conjugate of one of these words, and is therefore trivial in $W$. Thus $ab^{-1}=1$, and so $a=b$ in $W$. Therefore, replacing $A$ by $B$ does not change the element of $W$ represented by the word of the
whole walk.

After finitely many such moves, $P$ becomes the constant walk. Its corresponding word in $W$ is the empty word and hence represents the identity element of $W$. Therefore, the word of the original closed walk $P$ is also trivial in $W$. Thus, $w=x_{i_1}x_{i_2}\cdots x_{i_r}=1$
in $W$. Consequently, $\ker\varphi=\{1\}$, and $\varphi$ is injective. Hence $\varphi$ is an isomorphism and $W\cong H$. Since the $n+1$ involutions $\sigma_0,\ldots,\sigma_n$ are pairwise distinct and give the above Coxeter presentation, $(H,\{\sigma_0,\ldots,\sigma_n\})$ is a finite Coxeter system of rank $n+1$.
\end{proof}

\begin{corollary}\label{cor:deleted-color-coxeter} 
Let $n\geq3$, and let $\Gamma=\mathrm{Cay}(G;\tau_0,\ldots,\tau_n)$ be a Cayley crystallization of a connected closed $n$-manifold. If $\tau_0,\ldots,\tau_n$ are pairwise distinct, then, for every $i\in\Delta_n$, $\left(G;\{\tau_j:j\neq i\}\right)$ is a finite Coxeter system of rank $n$.
\end{corollary}

\begin{proof}
Since $\Gamma$ is contracted, $\Gamma_{\widehat{i}}$ is connected. Therefore, 
$\Gamma_{\widehat{i}}=\operatorname{Cay}\left(G;\{\tau_j:j\neq i\}\right).$ The graph $\Gamma_{\widehat{i}}$ represents the disjoint link of the vertex of color $i$ in $\mathcal K(\Gamma)$, so it is a  gem of $\Sp^{n-1}$. The remaining $n$ involutions are pairwise distinct. Since $n-1\geq2$, the result follows from \Cref{lem:cayley-coxeter-isomorphism}.
\end{proof}

\begin{lemma}\label{lem:graph-suspension}
Let $\Gamma$ be an $(n+1)$-regular colored graph, where $n\geq2$. Suppose that $\tau_0=\tau_1$, and let $\Lambda=\Gamma_{\widehat 1}$. Then $\|\mathcal K(\Gamma)\|\cong\Sigma\|\mathcal K(\Lambda)\|.$
\end{lemma}

\begin{proof}
Since $\Gamma$ is connected and every $1$-colored edge has a parallel $0$-colored edge, deleting all $1$-colored edges does not disconnect the
graph. Therefore, $\Lambda$ is connected.
For each vertex $v$ of $\Lambda$, let
$\sigma_v=[x_v,y_{2,v},\ldots,y_{n,v}]$
be the corresponding $(n-1)$-simplex of $\mathcal K(\Lambda)$. Here $x_v$ has color $0$, and $y_{j,v}$ has color $j$. Take two new points
$a$ and $b$. The suspension is obtained by taking a cone from $a$ and another cone from $b$ over $\mathcal K(\Lambda)$ and identifying their
common base $\mathcal K(\Lambda)$. Thus, for each $\sigma_v$, the suspension contains the two $n$-simplices $\sigma_v^a=[a,x_v,y_{2,v},\ldots,y_{n,v}]$ and $\sigma_v^b=[b,x_v,y_{2,v},\ldots,y_{n,v}],$
which are identified along $\sigma_v$.

For each vertex $v$ of $\Lambda$, take a separate copy of the $n$-simplex
$\tau_v=[a,b,y_{2,v},\ldots,y_{n,v}],$
and give $a,b,y_{2,v},\ldots,y_{n,v}$ the colors
$0,1,2,\ldots,n$, respectively. Here the symbols $a$ and $b$ denote the corresponding copies of the two suspension vertices.
Subdivide the edge $ab$ by inserting a vertex $x_v$ at its midpoint. The resulting two simplices are $\sigma_v^a=[a,x_v,y_{2,v},\ldots,y_{n,v}]$ and $\sigma_v^b=[b,x_v,y_{2,v},\ldots,y_{n,v}].$
Thus, the two suspension simplices together form an edge subdivision of $\tau_v$.

We form a new colored complex $K'$ by collecting all the simplices $\tau_v$ and identifying their faces according to the
identifications in the suspension. We claim that the colored dual graph of $K'$ is $\Gamma$.
Suppose that a $j$-colored edge of $\Lambda$ joins $v$ and $w$, where $j\geq2$. The identified faces of $\sigma_v$ and $\sigma_w$ contain $x_v$ and $x_w$, respectively. In the suspension, their cones from $a$ are identified, and their cones from $b$ are also identified. The $j$-colored face of $\tau_v$ contains the edge $ab$, and subdividing this edge at $x_v$ divides that face into exactly these two cones. 

Thus, the $j$-colored faces of $\tau_v$ and $\tau_w$ are identified. Therefore, a $j$-colored edge joins $v$ and $w$ in the dual graph of $K'$.

Now suppose that a $0$-colored edge of $\Lambda$ joins $v$ and $w$. The identified faces $\sigma_v$ and $\sigma_w$ are
$F_v=[y_{2,v},\ldots,y_{n,v}]$ and $F_w=[y_{2,w},\ldots,y_{n,w}],$ respectively. In the suspension, this gives the two identifications $[a,F_v]$ with $[a,F_w]$ and $[b,F_v]$ with $[b,F_w].$
The face $[a,F_v]$ contains every vertex of $\tau_v$ except $b$, which has color $1$, so it is $1$-colored face. Similarly, $[b,F_v]$ contains every vertex except $a$, which has color $0$, so it is $0$-colored face. The same holds for $\tau_w$. Thus, these two identifications give edges of
colors $1$ and $0$, respectively, between the vertices $v$ and $w$ in the dual graph of $K^\prime$.

Consequently, the colored dual graph of $K'$ is obtained from $\Lambda$ by adding a $1$-colored edge parallel to every $0$-colored edge. Since $\tau_0=\tau_1$, this graph is exactly $\Gamma$, and hence $K'$ is the colored complex associated with $\Gamma$. By construction, subdividing once each edge of $K'$ whose endpoints have colors $0$ and $1$ gives a complex isomorphic, as an uncolored
complex, to the suspension of $\mathcal K(\Lambda)$. Since an edge subdivision preserves the PL homeomorphism type, we obtain $\|\mathcal K(\Gamma)\|\cong\|K'\|
\cong\Sigma\|\mathcal K(\Lambda)\|.$
\end{proof}

\begin{corollary}\label{cor:repeated-involutions-sphere}
Let $\Gamma$ be a crystallization of a connected closed $n$-manifold $M$, where $n\geq2$. If two color
involutions coincide, then $M\cong \Sp^n$.
\end{corollary}

\begin{proof}
By permuting the colors, suppose that $\tau_0=\tau_1$, and put $\Lambda=\Gamma_{\widehat 1}$. Since $\Gamma$ is a crystallization of a closed $n$-manifold, $\mathcal K(\Gamma)$ has a unique vertex of
color $1$, and $\Lambda$ is the colored dual graph of the disjoint link of this vertex. Since $M$ is a closed $n$-manifold, this disjoint link is an $(n-1)$-sphere. Therefore, $\|\mathcal K(\Lambda)\|\cong\Sp^{n-1}.
$ It now follows from Lemma~\ref{lem:graph-suspension} that $M\cong\|\mathcal K(\Gamma)\|
\cong\Sigma\|\mathcal K(\Lambda)\|
\cong\Sigma\Sp^{n-1}
\cong\Sp^n.$
\end{proof}

\begin{theorem}\label{thm:repeated-involutions-structure}
Let $\Gamma$ be a Cayley crystallization of a connected closed $n$-manifold $M$.
Assume that at least two color involutions coincide. Let $S=\{s_1,\ldots,s_r\}$ be the set of distinct involutions among $\tau_0,\ldots,\tau_n$, and let $m_i$ be the multiplicity of $s_i$. Then the following statements hold.
\begin{enumerate}[(i)]
\item $M\cong\Sp^n$.
\item $(G_\Gamma,S)$ is a finite Coxeter system of rank $r$.
\item $m_i\geq2$ for every $i$, $m_1+\cdots+m_r=n+1$, and 
$1\leq r\leq\lfloor(n+1)/2\rfloor$.
\item After a permutation of the colors,
$$
\Gamma\cong
\operatorname{Cay}\left(G_\Gamma;
\underbrace{s_1,\ldots,s_1}_{m_1\text{ times}},\ldots,
\underbrace{s_r,\ldots,s_r}_{m_r\text{ times}}\right)
$$
as a colored graph.
\end{enumerate}
\end{theorem}

\begin{proof}
Part $(i)$ follows from \Cref{cor:repeated-involutions-sphere}. Since $\Gamma$ is a Cayley crystallization,
$\Gamma\cong\operatorname{Cay}(G_{\Gamma};\tau_0,\ldots,\tau_n)$. Since $\Gamma$ is contracted, deleting any one color leaves a connected Cayley graph. Therefore, $\langle\tau_j:j\neq c\rangle=G_\Gamma$ for every $c\in\Delta_n.$

We next prove that $(G_\Gamma,S)$ is a finite Coxeter system. If $r=1$, then $G_\Gamma=\langle s_1\rangle\cong \mathbb{Z}_2$, which is a Coxeter group of rank $1$. If $r=2$, put $q=\operatorname{ord}(s_1s_2)$. Then $G=\langle s_1,s_2\mid s_1^2=s_2^2=1,\ (s_1s_2)^q=1\rangle
$ is the finite dihedral Coxeter group of rank $2$.

Suppose that $r\geq3$. Choose one color for each member of $S$, and let $I$ be the resulting set of $r$ colors. Since $S$ generates $G_\Gamma$, the residue containing these colors is connected and is $\Gamma_I=\operatorname{Cay}(G_\Gamma;s_1,\ldots,s_r).$
Since $r\leq n$, $I$ is a proper subset of $\Delta_n$. The residue $\Gamma_I$ represents the disjoint link of an $(n-r)$-simplex of $\mathcal K(\Gamma)$. Since $\mathcal K(\Gamma)$ is $n$-sphere, this disjoint link is an $(r-1)$-sphere. The generators $s_1,\ldots,s_r$ are pairwise distinct, so \Cref{lem:cayley-coxeter-isomorphism} shows that $(G_\Gamma,S)$ is a finite Coxeter system of rank $r$. This proves $(ii)$.

Suppose that some $s_i$ occurs only once, and let $c$ be its unique color. Deleting color $c$ and using contractedness gives $G=\langle\tau_j:j\neq c\rangle=\langle S\setminus\{s_i\}\rangle.$
This is impossible because $S\setminus\{s_i\}$ is a proper subset of the generating set $S$, and therefore it generates a proper subgroup of $G_\Gamma$ by \Cref{cor:proper-special-subgroup}. Therefore $m_i\geq2$ for every $i$. Since there are $n+1$ colors, $m_1+\cdots+m_r=n+1$, and consequently $2r\leq n+1$. This proves $(iii)$. Grouping equal color involutions together gives the Cayley graph in $(iv)$.
\end{proof}

\begin{corollary}\label{cor:cayleysphere}
Let $\Gamma$ be a Cayley crystallization of a connected closed $n$-manifold $M$. Then $M\cong\Sp^n$ if and only if at least two color involutions coincide.

\end{corollary}

\begin{proof}
    If at least two color involutions coincide, then $M\cong\Sp^n$ due to \Cref{thm:repeated-involutions-structure} (i). Now, if $M\cong\Sp^n$ and all color involutions are pairwise distinct, then $(G_\Gamma,\{ \tau_0,\ldots,\tau_n\})$ is a finite Coxeter system of rank $n+1$ due to \Cref{lem:cayley-coxeter-isomorphism}. Since $\Gamma$ is a crystallization, $(G_\Gamma,\{ \tau_i\ |\ 0\le i\le n, i\neq j\})$ is a finite Coxeter system of rank $n$ for $j\in \Delta_n$. Due to \Cref{cor:proper-special-subgroup}, this is not possible. It implies that at least two color involutions coincide.
\end{proof}

\section{Cayley crystallizations of projective spaces and tori}

The crystallizations discussed in this section are known. Our purpose is to describe them in the form needed for the classification in \Cref{sec:5} and to identify the colored graphs explicitly as Cayley graphs. For $\mathbb{R}P^n$, we use the standard crystallization obtained from the antipodal quotient of the boundary of the $(n+1)$-dimensional cross-polytope. For the $n$-torus $\mathbb T^n=(\Sp^1)^n,$ we use a known contracted triangulation and label its maximal simplices by the elements of $S_{n+1}$. We identify the corresponding colored dual graphs of $\mathbb{R}P^n$ and $\mathbb T^n$ with $\mathrm{Cay}\left(\mathbb Z_2^n;e_1,\ldots,e_n,e_1+\cdots+e_n\right)$ and
$\mathrm{Cay}\left(S_{n+1};(12),(23),\ldots,(n\;\;n+1),(1\;\;n+1)\right),$ respectively. 

\begin{lemma}\label{lem:projective-space-cayley}
For every $n\geq2$, let $e_1,\ldots,e_n$ be the standard basis of $\mathbb Z_2^n$. Then the colored Cayley graph
$\Gamma_n=\operatorname{Cay}\left(\mathbb Z_2^n;
e_1,\ldots,e_n,e_1+\cdots+e_n\right)$
is a Cayley crystallization of $\mathbb{R}P^n$.
\end{lemma}

\begin{proof}
Let $u_1,\ldots,u_{n+1}$ be the standard basis vectors of $\mathbb R^{n+1}$. Let $P$ be the $(n+1)$-dimensional cross-polytope with vertices ${\pm u_1,\ldots,\pm u_{n+1}}$, and color both $u_i$ and $-u_i$ by $i-1$. Its boundary is a $n$-sphere, and each facet contains exactly one vertex from each opposite pair. The antipodal map preserves colors, and the quotient $\partial P/(x\sim-x)$ is $\mathbb{R}P^n$.
The $n$-simplices of the quotient correspond to pairs of antipodal facets. In each pair, exactly one facet contains $u_{n+1}$, while the other contains $-u_{n+1}$. We label the pair using the facet containing $u_{n+1}$. Thus, the quotient simplices are indexed by $v=(v_1,\ldots,v_n)\in\mathbb Z_2^n$, with representative $F_v=\operatorname{conv}\left\{
(-1)^{v_1}u_1,\ldots,(-1)^{v_n}u_n,u_{n+1}
\right\}.$ 

For $1\leq i\leq n$, remove the color-$(i-1)$ vertex $(-1)^{v_i}u_i$ from $F_v$. The resulting face contains one vertex from every opposite pair except ${u_i,-u_i}$. Exactly two facets contain this face, obtained by adding either $u_i$ or $-u_i$. One is $F_v$, and the other is obtained by changing only its $i$th sign, namely $F_{v+e_i}$. Therefore, the corresponding vertices $v$ and $v+e_i$ of the quotient dual graph are joined by an edge of color $i-1$.
Next, remove the color-$n$ vertex $u_{n+1}$ from $F_v$. The other facet containing this face is $F'_v=\operatorname{conv}\left\{
(-1)^{v_1}u_1,\ldots,(-1)^{v_n}u_n,-u_{n+1}
\right\}.$ To label its antipodal pair, we use the facet $-F'_v$, which contains $u_{n+1}$. Reversing all signs gives $-F'_v=F_{v+e_1+\cdots+e_n}.$
Therefore, an edge of color $n$ joins $v$ to $v+e_1+\cdots+e_n$. Thus, the colored dual graph of this decomposition of $\mathbb{R}P^n$ is $\operatorname{Cay}\left(\mathbb Z_2^n;
e_1,\ldots,e_n,e_1+\cdots+e_n\right)=\Gamma_n.
$ The quotient contains exactly one vertex of each color, since the antipodal vertices $u_i$ and $-u_i$ are identified. Consequently, its colored dual graph is contracted, so $\Gamma_n$ is a crystallization of $\mathbb{R}P^n$.
Clearly, $|V(\Gamma_n)|=2^n$. The color involutions of $\Gamma_n$ are the translations by $e_1,\ldots,e_n$ and $e_1+\cdots+e_n$. Since
$e_1,\ldots,e_n$ generate $\mathbb Z_2^n$, these involutions generate the translation group, which acts regularly on $\mathbb Z_2^n$. Thus, by \Cref{prop:equality-regular-action},
$|G_{\Gamma_n}|=|V(\Gamma_n)|=|\mathbb Z_2^n|=2^n.$ Therefore, $\Gamma_n$ is a Cayley crystallization of $\mathbb{R}P^n$.
\end{proof}

We next consider the $n$-torus. We first identify the edge-colored graph given in \cite[Section~3]{AgarwalBasak2025} as a Cayley graph of the symmetric group $S_{n+1}$. We then show that the contracted triangulations given in \cite[Proposition~3.1]{AvvakumovKarasev2025} and \cite[Section~3]{AgarwalBasak2025} are isomorphic. 

\begin{lemma}\label{lem:torus-triangulations-coincide}
For $n\geq2$, let $\mathcal T$ be the standard $\mathbb{Z}^n$-invariant triangulation of
$\mathbb R^n$. Let $\mathcal T_{1}=\mathcal T/A$ be the contracted triangulation of $\mathbb T^n$ given in \cite[Proposition~3.1]{AvvakumovKarasev2025} where $A$ is the subgroup of $\mathbb{Z}^n$ generated by the elements with coordinate sum divisible by $n+1$. Let $\Gamma'$ be the edge-colored graph introduced in \cite[Section~3]{AgarwalBasak2025}, and let $\mathcal T_{2}=\mathcal K(\Gamma')$. Then, the edge-colored graph $\Gamma'$ is isomorphic to
$
\operatorname{Cay}\left(S_{n+1};
(12),(23),\ldots,(n\;\;n+1),(1\;\;n+1)\right).
$
Moreover, $\mathcal T_{1}$ and $\mathcal T_{2}$ are isomorphic as colored simplicial cell complexes and hence, $$\Gamma' \cong \operatorname{Cay}\left(S_{n+1};
(12),(23),\ldots,(n\;\;n+1),(1\;\;n+1)\right) $$ is a Cayley crystallization of $\mathbb T^n$.
\end{lemma}

\begin{proof}

Consider the standard triangulation of the $(n+1)$-cube $[0,1]^{n+1}$. Its maximal simplices correspond to paths from $(0,\ldots,0)$ to $(1,\ldots,1)$ that change one coordinate from $0$ to $1$ at each step. Along such a path, each coordinate changes exactly once. Let $w(j)$ be the coordinate changed at the $j^{th}$ step. Then $w(1),\ldots,w(n+1)$ are the distinct elements of $\{1,\ldots,n+1\}$, so $w\in S_{n+1}$. Conversely, every permutation $w\in S_{n+1}$ determines such a path by specifying the coordinate changed at each step.

Let $u_1,\ldots,u_{n+1}$ be the standard basis vectors of $\mathbb R^{n+1}$. The vertices of the path corresponding to $w$ are $q_0(w)=0$ and $q_j(w)=u_{w(1)}+\cdots+u_{w(j)}$ for $1\leq j\leq n+1$. Since the successive differences $q_j(w)-q_{j-1}(w)=u_{w(j)}$ are the $n+1$ distinct standard basis vectors, these $n+2$ vertices are affinely independent and span an $(n+1)$-simplex. As $w$ ranges over $S_{n+1}$, these simplices form the standard staircase triangulation $K$ of the $(n+1)$-cube.

Every maximal simplex contains the same endpoint $t=q_{n+1}(w)=(1,\ldots,1)$. Since $t$ is a boundary vertex of the triangulated $(n+1)$-ball $K$, its link $\operatorname{lk}_K(t)$ is a triangulated  $n$-ball. Its $n$-simplices are $\sigma_w=[q_0(w),q_1(w),\ldots,q_n(w)]$, where $w\in S_{n+1}$. Color $q_j(w)$ by $j$ for $0\leq j\leq n$. This coloring is well defined because $q_j(w)$ has exactly $j$ coordinates equal to $1$, independently of the simplex containing it. Label the dual vertex corresponding to $\sigma_w$ by $w$. These labels gives a bijection between the dual vertices and the elements of $S_{n+1}$.

We first determine the edges of colors $1,\ldots,n$. Fix $w\in S_{n+1}$ and $j\in\{1,\ldots,n\}$. The face of $\sigma_w$ opposite color $j$ is obtained by removing $q_j(w)$. Put $s_j=(j\;\;j+1)$ and $w'=ws_j$. Then $w'(j)=w(j+1)$, $w'(j+1)=w(j)$, and $w'(k)=w(k)$ for all other $1\le k\le n+1$. The paths corresponding to $w$ and $w'$ agree before step $j$. At step $j$, their vertices are $q_j(w)=q_{j-1}(w)+u_{w(j)}$ and $q_j(w')=q_{j-1}(w)+u_{w(j+1)}$, which are distinct. At step $j+1$, the paths meet again because $q_{j+1}(w')=q_{j-1}(w)+u_{w(j+1)}+u_{w(j)}=q_{j+1}(w)$. All subsequent steps agree. Therefore, $q_k(w')=q_k(w)$ for every $k\neq j$, and $\sigma_w$ and $\sigma_{w'}$ share the face opposite to the  $j$-colored vertices. Since this face belongs to at most two $n$-simplices in the triangulated $n$-ball, the $j$-colored neighbor of $w$ in the dual graph is $ws_j$.

We now determine the edges of color $0$. In the construction of $\Gamma'$, a $0$-colored edge joins each vertex to the endpoint reached by following the sequence of colors $n,n-1,\ldots,2,1,2,\ldots,n-1,n$. Since following an edge of color $j$ corresponds to right multiplication by $s_j$, the endpoint starting from $w$ is $ws_ns_{n-1}\cdots s_2s_1s_2\cdots s_{n-1}s_n$. Now
$$
s_ns_{n-1}\cdots s_2s_1s_2\cdots s_{n-1}s_n
=(s_ns_{n-1}\cdots s_2)s_1(s_ns_{n-1}\cdots s_2)^{-1}
=(1\;\;n+1).
$$
Therefore, a $0$-colored edge joins $w$ to $w(1\;\;n+1)$. Together with the adjacency rules for colors $1,\ldots,n$, this proves that $\Gamma'$ and $\operatorname{Cay}\left(S_{n+1};
(1\;\;n+1),(12),(23),\ldots,(n\;\;n+1)\right)$ are color-preserving isomorphic.
Therefore, the edge-colored graph $\Gamma'$ is isomorphic to the  Cayley graph $$\operatorname{Cay}\left(S_{n+1};
(12),(23),\ldots,(n\;\;n+1),(1\;\;n+1)\right).$$ 

Now, consider the standard $\mathbb{Z}^n$-invariant triangulation $\mathcal T$ of $\mathbb{R}^n$ which is formed by the tiling of unit $n$-cubes with the standard staircase triangulation. Consider the subgroup of $\mathbb{Z}^n$, generated by the elements with coordinate sum divisible by $n+1$. That is, the subgroup $$A=\langle \{e_i+(1,1,\dots,1)\mid 1\le i\le n\}\rangle.$$

It is proved in \cite{AvvakumovKarasev2025} that $\mathcal T_{1}=\mathcal T/A$ is a contracted triangulation of $\mathbb T^n$. Here, we observe that this contracted triangulation is isomorphic to the contracted triangulation conjectured in \cite{AgarwalBasak2025}. For this, we first note that $\mathcal T/A =[-1,1]^n/A$. For this we need to prove that any unit cube of $\mathcal T$ lies in the $A$-orbit of a unit cube from $[-1,1]^n$. Let us denote a unit cube by its vertex with maximal coordinates. For example, for $n=2$, the unit cubes of $[-1,1]^2$ are $(0,0),(1,0),(0,1),(1,1)$. Consider any unit cube of $\mathcal T$, say $(x_1,x_2,\dots,x_n)$. If $x_1+x_2+\cdots +x_n \equiv k$ mod$(n+1)$, then it lies in the orbit of the unit cube $(\underbrace{1,1,\cdots,1}_{k-times},0,0,\cdots,0)$. Therefore, $\mathcal T/A=[-1,1]^n/A$. Since, two unit cubes of $[-1,1]^n$ with same number of $1'$s are identical in $[-1,1]^n/A$, there are exactly $n+1$ cubes in $[-1,1]^n/A$. Stacking all the $n$-simplices closer to the origin (color $0$ vertex), we get a contracted triangulation of $\mathbb T^n$.

Note that a vertex $(x_1,x_2,\cdots,x_n)$ is colored by the color $(x_1+x_2+\cdots+x_n)$ mod$(n+1)$. Consider this contracted triangulation in $\mathbb{R}^{n+1}$ with vertices $(x_1,x_2,\cdots,x_n)$ mapped to $(x_1+1,x_2+1,\cdots,x_n+1,1)$ if at least one $x_i=-1$ and to $(x_1,x_2,\cdots,x_n,0)$ if no $x_i=-1$. We color the vertices by the same rule as earlier, i.e., a vertex $x$ is colored by the color $\sum_{i=1}^{n+1}x_i$ mod$(n+1)$. Thus, this mapping preserves the coloring. If we remove all the identifications of faces opposite to the color $0$ vertex (origin), it is nothing but the link of the vertex $t=(1,1,\cdots,1)\in \mathbb{R}^{n+1}$ in the staircase triangulation $K$ of the $(n+1)$-cube. This link lk$_K(t)$ is a triangulation of the $n$-ball with $(n+1)!$ simplices. 

Two boundary faces of this $n$-ball are identified if they are in the same $A$-orbit. In $\Gamma'$ two vertices $w_1, w_2$ are joined by an edge of color $0$ if they can be reached to each other by following the path of edges colored by $n,n-1,\dots,2,1,2,\dots,n-1,n$. As shown above, it implies $w_2=w_1(1\;\;n+1)$ in $\operatorname{Cay}\left(S_{n+1};
(1\;\;n+1),(12),(23),\ldots,(n\;\;n+1)\right)$. We have $\sigma_{w_1}=[q_0(w_1),q_1(w_1),\dots, q_n(w_1)]$ in  lk$_K(t)$. Since $w_2=w_1(1\;\;n+1)$, $q_j(w_2)=q_j(w_1)-q_1(w_1)+q_{n+1}(w_1)-q_{n}(w_1)=q_j(w_1)-u_{w_1(1)}+u_{w_1(n+1)}$ for all $1\le j\le n$. Since coordinate sum of the vector $u_{w_1(n+1)}-u_{w_1(1)}$ is $0$, we have that $0$-colored faces of $\sigma_{w_1}$ and $\sigma_{w_2}$ are in the same $A$-orbit.  Therefore, the contracted triangulations $\mathcal T_{1}$ and $\mathcal T_{2}$ are isomorphic. Hence, $$\Gamma' \cong \operatorname{Cay}\left(S_{n+1};
(12),(23),\ldots,(n\;\;n+1),(1\;\;n+1)\right) $$ is a Cayley crystallization of $\mathbb T^n$.
\end{proof}

\section{Classification of Cayley crystallizations}\label{sec:5}
We now classify connected closed PL manifolds that admit Cayley crystallizations. We treat dimension $2$ separately, and then consider all dimensions $n\geq 3$. In each case, we first determine the possible color groups and color involutions and then identify the represented manifolds.

\subsection{Dimension $2$ Case}

In dimension $2$, contractedness implies that every two color involutions generate the full color group. This reduces the problem to finite groups generated by two involutions.

\begin{theorem}\label{thm:dim2-crystallization}
Let $(\Gamma,\gamma)$ be a Cayley crystallization of a closed connected $2$-manifold $M$, with $|V(\Gamma)|=2p$. Then either $M$ is orientable or $M\cong\mathbb{R}P^2$. Conversely, every closed orientable surface and $\mathbb{R}P^2$ admits a Cayley  crystallization.
\end{theorem}

\begin{proof}
Let $G_\Gamma=\langle\tau_0,\tau_1,\tau_2\rangle$.  Since $\Gamma$ is contracted, each graph obtained by deleting one color is connected. By \Cref{prop:residues-orbits}, each of the subgroups $\langle\tau_0,\tau_1\rangle$,
$\langle\tau_0,\tau_2\rangle$, and
$\langle\tau_1,\tau_2\rangle$ acts transitively on $V(\Gamma)$. Since $G_\Gamma$ acts regularly on $V(\Gamma)$, every subgroup of $G_\Gamma$
acts freely. Thus, by the orbit-stabilizer theorem, each of
these transitive subgroups has order $|V(\Gamma)|=2p$. As they are subgroups of $G_\Gamma$, they must coincide with $G_\Gamma$. Therefore,
$G_\Gamma=\langle\tau_0,\tau_1\rangle
=\langle\tau_0,\tau_2\rangle
=\langle\tau_1,\tau_2\rangle$. Thus every two of the three color involutions generate $G_\Gamma$.

For $p>1$, the group $G_\Gamma$ is generated by two distinct involutions and is therefore a finite dihedral group. Since $|G_\Gamma|=2p$, we have $G_\Gamma\cong D_p=\langle r,s\mid r^p=s^2=1,\ srs=r^{-1}\rangle$, where $|D_p|=2p$. We now consider the possible values of $p$.

Suppose first that $p>2$ is odd. Every element of $D_p$ is either of the form $r^j$ or $r^js$ for some $j\ge 0$. Since $p$ is odd, no non-identity rotation $r^j$ is an involution. If $(r^j)^2=1$, then $2j\equiv0\pmod p$. Since $\gcd(2,p)=1$, we get $j\equiv0\pmod p$. On the other hand, every reflection $r^js$ is an involution, because $(r^js)^2=r^jsr^js=r^jr^{-j}s^2=1$. Thus every non-identity involution of $D_p$ is a reflection. Each color involution is fixed-point-free and is therefore non-identity. We may consequently write $\tau_i=r^{a_i}s$, where $0\leq a_i<p$ and $i=0,1,2$.

By \Cref{prop:equality-regular-action}, we identify $\Gamma$ with the colored Cayley graph $\operatorname{Cay}(D_p;\tau_0,\tau_1,\tau_2)$. The group has the disjoint union $D_p=\langle r\rangle\sqcup\langle r\rangle s$, where $\langle r\rangle$ is the rotation subgroup and $\langle r\rangle s$ is the set of reflections. Right multiplication by a reflection sends a rotation to a reflection and a reflection to a rotation. It follows that every $\tau_i$ interchanges $\langle r\rangle$ and $\langle r\rangle s$. Therefore, every edge of $\Gamma$ has one endpoint in $\langle r\rangle$ and the other in $\langle r\rangle s$, so $\Gamma$ is bipartite. A crystallization of a closed manifold is bipartite if and only if the represented manifold is orientable. Consequently, $M$ is orientable.

We next show that $p>2$ cannot be even. If $p$ is even, then $D_p$ has exactly one non-identity involution in the rotation subgroup $\langle r\rangle$, namely $r^{p/2}$. This involution cannot be one of the $\tau_i$, because together with any other involution it generates a subgroup of order at most $4$, whereas $|D_p|>4$. Since every two of $\tau_0,\tau_1,\tau_2$ generate $D_p$, we find that all three must be reflections. Write $\tau_0=r^as$, $\tau_1=r^bs$, and $\tau_2=r^cs$.

For two reflections $r^us$ and $r^vs$, their product is $(r^us)(r^vs)=r^{u-v}$. Therefore, they generate $D_p$ if and only if $r^{u-v}$ generates $\langle r\rangle$, which is equivalent to $\gcd(u-v,p)=1$. Since every two color involutions generate $D_p$, we obtain $\gcd(a-b,p)=\gcd(a-c,p)=\gcd(b-c,p)=1$. Since $p$ is even, each of the differences $a-b$, $a-c$, and $b-c$ must be odd. However, among the three integers $a,b,c$, at least two have the same parity, so their difference is even. This is a contradiction. Thus no such crystallization exists when $p>2$ is even.

It remains to consider $p=1$ and $p=2$. If $p=1$, then $\Gamma$ has two vertices and is the standard $2$-vertex crystallization of $\Sp^2$. If $p=2$, then $G_\Gamma\cong D_2\cong\mathbb{Z}_2\oplus\mathbb{Z}_2$. Since every two color involutions generate $G_\Gamma$, the involutions $\tau_0,\tau_1,\tau_2$ are its three non-identity elements. The corresponding colored Cayley graph is $K_4$, with its three perfect matchings as the color classes. A crystallization with $2p$ vertices satisfies $\chi(M)=3-p$. Therefore, when $p=2$, we have $\chi(M)=1$. It follows that $M\cong\mathbb{R}P^2$.

We now prove the converse. The sphere $\Sp^2$ has the standard $2$-vertex crystallization $\Gamma_1$ in which the two vertices are joined by one edge of each color. All three color involutions are the same transposition, so $|G_{\Gamma_1}|=2=|V(\Gamma_1)|$.

Let $M=S_g$ be the closed orientable surface of genus $g\geq1$, and put $p=2g+1$. Consider the dihedral group $D_p=\langle r,s\mid r^p=s^2=1,\ srs=r^{-1}\rangle$, which has order $2p$. Define $\tau_0=s$, $\tau_1=rs$, and $\tau_2=r^2s$. These are non-identity involutions. Moreover, $\tau_0\tau_1=r^{-1}$, $\tau_0\tau_2=r^{-2}$, and $\tau_1\tau_2=r^{-1}$. Since $p$ is odd, both $r$ and $r^2$ generate the rotation subgroup $\langle r\rangle$. Consequently, every two of $\tau_0,\tau_1,\tau_2$ generate $D_p$.

Let $\Gamma_2=\mathrm{Cay}(D_p;\tau_0,\tau_1,\tau_2)$. Since the generators are non-identity involutions, $\Gamma_2$ is a $3$-colored graph with $|V(\Gamma_2)|=|D_p|=2p$. Since every two generators generate $D_p$, deleting any one color leaves a connected Cayley graph. Thus $\Gamma_2$ is contracted. The associated colored complex is a closed connected surface, and it follows that $\Gamma_2$ is a crystallization of this surface. Moreover, by \Cref{prop:equality-regular-action}, its color group satisfies $|G_{\Gamma_2}|=|V(\Gamma_2)|=2p$.

As in the first part of the proof, the three reflection generators interchange the two sets $\langle r\rangle$ and $\langle r\rangle s$. Therefore, $\Gamma_2$ is bipartite. This implies that the surface represented by $\Gamma_2$ is orientable. Since $\Gamma_2$ is contracted and has $2p$ vertices, its associated colored triangulation has three vertices, $3p$ edges, and $2p$ triangles. Its Euler characteristic is consequently $\chi=3-3p+2p=3-p$. Since $p=2g+1$, we obtain $\chi=2-2g$. By the classification of closed orientable surfaces, it follows that $\Gamma_2$ represents $S_g$. Thus every closed orientable surface admits a Cayley crystallization.

Now, consider $G_\Gamma=\mathbb{Z}_2\oplus\mathbb{Z}_2$ and use its three non-identity elements as the three color involutions. Every two of them generate $G_\Gamma$, so the corresponding $4$-vertex colored Cayley graph is contracted. It is therefore a crystallization of a closed connected surface. By \Cref{prop:equality-regular-action}, its color group has order $4$, which is equal to its number of vertices. The represented surface has Euler characteristic $1$. Consequently, it is $\mathbb{R}P^2$. This completes the proof.
\end{proof}

\begin{corollary}\label{cor:dimension-two-orders}
A closed connected surface admits a Cayley crystallization if and only if it is orientable or is homeomorphic to $\mathbb{R}P^2$. Moreover, if $N_h$ is the closed non-orientable surface of genus $h\geq2$, then every crystallization $\Gamma$ of $N_h$ satisfies $|V(\Gamma)|=2h+2$ and $|G_\Gamma|\geq4h+4$. In particular, $N_h$ does not admit a Cayley crystallization.
\end{corollary}

\begin{proof}
The first statement follows directly from \Cref{thm:dim2-crystallization}.

Let $N_h$ be the closed non-orientable surface of genus $h\geq2$, and let $\Gamma$ be a crystallization of $N_h$ with $|V(\Gamma)|=2p$. The associated colored triangulation has three vertices, $3p$ edges, and $2p$ triangles. Therefore,
$\chi(N_h)=3-3p+2p=3-p$.
Since $\chi(N_h)=2-h$, we obtain $2-h=3-p$, so $p=h+1$. Consequently, $|V(\Gamma)|=2p=2h+2$.

By \Cref{thm:dim2-crystallization}, $N_h$ does not admit a Cayley crystallization. Thus, the action of $G_\Gamma$ on $V(\Gamma)$ is not regular. Applying \Cref{cor:group-order-gap}, we obtain
$|G_\Gamma|\geq2|V(\Gamma)|=4h+4$.
\end{proof}

\subsection{Dimension $n\ge 3$ Case}

In this subsection, we classify all  $n$-manifolds admitting Cayley crystallizations for $n\ge 3$. 

\begin{lemma}\label{lem:algebraic-classification-distinct-general}

Let $n\geq3$, and let $(\Gamma,\gamma)$ be a Cayley crystallization of a connected closed  $n$-manifold such that $|V(\Gamma)|=2p$. Let $G_\Gamma=\langle\tau_0,\ldots,\tau_n\rangle$ be the group generated by the color involutions. Suppose that $\tau_0,\ldots,\tau_n$ are pairwise distinct. Then, up to a group isomorphism and a permutation of the colors, exactly one of the following possibilities occurs.
\begin{enumerate}[(i)]
\item $p=2^{n-1}$, $G_\Gamma=\mathbb Z_2^n$, and the color involutions are $\tau_i=e_{i+1}$ for $0\leq i\leq n-1$ and $\tau_n=e_1+\cdots+e_n$.
\item $p=(n+1)!/2$, $G_\Gamma= S_{n+1}$, and the color involutions are $\tau_i=(i+1\;\;i+2)$ for $0\leq i\leq n-1$ and $\tau_n=(1\;\;n+1)$.
\item $n=3$, $p=60$, and $G_\Gamma= A_5\times\mathbb Z_2$, where $\mathbb Z_2=\{0,1\}$ and $A_5$ is the group of even permutations of $\{1,2,3,4,5\}$. Under a suitable identification, $\tau_0=((13)(24),1)$, $\tau_1=((14)(23),1)$, $\tau_2=((15)(24),1)$, and $\tau_3=((14)(25),1)$.
\end{enumerate}
\end{lemma}

\begin{proof}
By \Cref{prop:equality-regular-action}, we identify $\Gamma$ with $\operatorname{Cay}(G_\Gamma;\tau_0,\ldots,\tau_n)$. By \Cref{cor:deleted-color-coxeter}, for every color $i$, the pair $(G_\Gamma,\{\tau_j:j\neq i\})$ is a finite Coxeter system of rank $n$. In particular, $\langle\tau_j:j\neq i\rangle=G_\Gamma$ for every $i$. For distinct colors $i,j$, let $m_{ij}=\operatorname{ord}(\tau_i\tau_j)$. Following \Cref{defi:coxeter} for Coxeter diagrams, let $D$ be the graph on $\{0,\ldots,n\}$ in which $i$ and $j$ are joined by an edge labeled $m_{ij}$ whenever $m_{ij}>2$. Since the involutions are pairwise distinct, two distinct vertices are non-adjacent in $D$ when their involutions commute. For every $i$, deleting vertex $i$ from $D$ gives the Coxeter diagram $D-i$ of $(G_\Gamma,\{\tau_j:j\neq i\})$, with each remaining vertex $j$ corresponding to the generator $\tau_j$. Each connected component of a finite Coxeter diagram is a tree by \cite{Coxeter, Davis}. Therefore, every $D-i$ is a forest.

We claim that $D$ has no vertex of degree $1$. Suppose that $i$ has exactly one neighbour $j$. Then $\tau_i$ commutes with every member of $\{\tau_k:k\neq j\}$. Since these $n$ involutions generate $G_\Gamma$, the element $\tau_i$ commutes with every element of $G_\Gamma$, including $\tau_j$. This contradicts the edge joining $i$ and $j$ in $D$.

Suppose that $D$ has an edge. Every vertex in the connected component containing that edge has degree at least $2$, so this component contains a cycle. Such a cycle cannot have fewer than $n+1$ vertices, since deleting a vertex outside the cycle would leave a cycle in some $D-i$, which is a contradiction. Therefore, the cycle contains all $n+1$ vertices of $D$. It has no chord, because a chord would produce a cycle with fewer than $n+1$ vertices. Thus $D$ is either edgeless or an $(n+1)$-cycle.

\medskip
\noindent\textbf{Case 1. $D$ is edgeless.}
Every diagram $D-i$ consists of $n$ isolated vertices, and all $n+1$ involutions commute. Each isolated vertex represents a Coxeter group of type $A_1$, which is isomorphic to $\mathbb Z_2$ (see \cite[Example~6.7.1]{Davis}). The group of a disconnected Coxeter diagram is the direct product of the groups corresponding to its connected components (\cite[Proposition~4.1.7]{Davis}). Therefore, $G_\Gamma\cong\mathbb Z_2^n$.

Choose $\tau_0,\ldots,\tau_{n-1}$ as a basis of $\mathbb Z_2^n$ and write $\tau_i=e_{i+1}$ for $0\leq i\leq n-1$. Write $\tau_n=\varepsilon_1e_1+\cdots+\varepsilon_ne_n$, where $\varepsilon_i\in\mathbb Z_2$. If $\varepsilon_1=0$, then $\tau_1,\ldots,\tau_n$ would all belong to the proper subgroup $\langle e_2,\ldots,e_n\rangle$, contradicting the fact that these $n$ involutions generate $G_\Gamma$. The same argument applies to every coefficient. Thus $\varepsilon_1=\cdots=\varepsilon_n=1$, and therefore $\tau_n=e_1+\cdots+e_n$. Since $|G_\Gamma|=2^n=2p$, we have $p=2^{n-1}$. This gives~$(i)$.

\medskip
\noindent\textbf{Case 2. $D$ is an $(n+1)$-cycle.}
Deleting any vertex removes its two incident edges, therefore every $D-i$ is a path on $n$ vertices. In particular, every $D-i$ is a connected finite Coxeter diagram. By \cite[Page 618]{Coxeter} and \cite[Theorem~C.1.2 and Table~6.1]{Davis}, the possible types of these paths are as follows. The edge labels are listed up to reversal of the path.
\begin{itemize}
\item For $n=3$, the types are $A_3$, $B_3$, and $H_3$, with edge labels $(3,3)$, $(3,4)$, and $(3,5)$, respectively. Their group orders are $24$, $48$, and $120$, respectively.
\item For $n=4$, the types are $A_4$, $B_4$, $F_4$, and $H_4$, with edge labels $(3,3,3)$, $(4,3,3)$, $(3,4,3)$, and $(5,3,3)$, respectively. Their group orders are $120$, $384$, $1152$, and $14400$, respectively.
\item For $n\geq5$, the types are $A_n$ and $B_n$. The diagram $A_n$ has all edge labels equal to $3$, while $B_n$ has one end edge labeled $4$ and all other edges labeled $3$. Their group orders are $(n+1)!$ and $2^n n!$, respectively.
\end{itemize}
For each fixed $n$, the possible types have distinct group orders. Since all the diagrams $D-i$ give the same group $G_\Gamma$, they have the same type.

Suppose that their common type differs from $A_n$. Then, every $D-i$ contains exactly one edge whose label is greater than $3$. Let $N$ be the number of such edges in $D$. Each appears in exactly $n-1$ of the diagrams $D-i$, since it disappears when either of its endpoints is deleted. On the other hand, each of the $n+1$ diagrams $D-i$ contains one such edge. Thus, we get $(n-1)N=n+1$. Thus $N=1+2/(n-1)$, which is an integer only when $n=3$. In this case, $N=2$, and the two edges with labels greater than $3$ are opposite in the four-cycle. If they had a common endpoint, deleting it would remove both edges, which is not possible. Thus, the labels of $D$ alternate between $3$ and $4$ when the common type is $B_3$, and between $3$ and $5$ when the common type is $H_3$.

\smallskip
\noindent\textbf{Case 2(a). Every $D-i$ has type $A_n$.}
Since every edge of $D$ belongs to some $D-i$, all edges of $D$ have label $3$. Consequently, $G_\Gamma\cong  S_{n+1}$ (see \cite[Example~6.7.1]{Davis}). After ordering the colors cyclically along $D$, the diagram $D-n$ is the path with successive vertices $0,1,\ldots,n-1$. We choose an isomorphism $G_\Gamma\cong S_{n+1}$ under which $\tau_0=(12)$, $\tau_1=(23)$, $\ldots$, $\tau_{n-1}=(n\;\;n+1)$. This is possible because these adjacent transpositions form the standard Coxeter generating set of type $A_n$ for $S_{n+1}$.

For $n=3$, since $\tau_0\tau_3$ has order $3$, $(\tau_0\tau_3)\tau_0(\tau_0\tau_3)^{-1}=\tau_3$. Thus, $\tau_0$ and $\tau_3$ are conjugate and hence $\tau_3$ is a transposition. Since it is distinct from and commutes with $\tau_1=(23)$, it fixes $2$ and $3$. Thus, $\tau_3=(14)$. We also have $\langle \tau_j:j\neq i\rangle \cong S_{4} \cong  G_\Gamma$ for every $i\in \Delta_3$. This proves~$(ii)$ when $n=3$.

For $n\geq4$, the last involution can be determined as follows. Since vertex $n$ is non-adjacent to vertices $1,\ldots,n-2$, the involution $\tau_n$ commutes with $(23),(34),\ldots,(n-1\;\;n)$. Therefore, $(\tau_n(k)\;\;\tau_n(k+1))=(k\;\;k+1)$ for $2\leq k\leq n-1$. Thus, $\tau_n$ preserves every set $\{k,k+1\}$ for $2\leq k\leq n-1$. In particular, it preserves both $\{2,3\}$ and $\{3,4\}$, so it fixes their common element $3$. It follows that $\tau_n$ also fixes $2$ and $4$. If $n>4$, then $\tau_n$ fixes $5$. Continuing in this way, we find that $\tau_n$ fixes every element of $\{2,\ldots,n\}$. Since $\tau_n$ is non-identity, $\tau_n=(1\;\;n+1)$. We also have $\langle \tau_j:j\neq i\rangle \cong S_{n+1} \cong  G_\Gamma$ for every $i\in \Delta_n$. Therefore, up to a group isomorphism and a permutation of the colors, the involutions are $\tau_i=(i+1\;\;i+2)$ for $0\leq i\leq n-1$ and $\tau_n=(1\;\;n+1)$. Thus, $2p=|S_{n+1}|=(n+1)!$, which proves~$(ii)$.

\smallskip
\noindent\textbf{Case 2(b). Every $D-i$ is of common type $B_3$ or $H_3$.}
Choose one vertex and label it $0$ and then we go around the cycle starting with the edge labeled $3$. We name the next three vertices $2,1,3$. The  edge labels are then $3,d,3,d$, where $d=4$ or $5$. The pairs $\{0,1\}$ and $\{2,3\}$ are non-adjacent in $D$, so $m_{01}=m_{23}=2$. The four edges give $m_{02}=m_{13}=3$ and $m_{03}=m_{12}=d$.

\smallskip
\noindent\textbf{Subcase $d=4$.}
The diagram $D-3$ is the path on the vertices $0,2,1$ with edge labels $3,4$. Thus $(G_\Gamma,\{\tau_0,\tau_1,\tau_2\})$ is a Coxeter system of type $B_3$. Consider a map  $\pi$ which assigns $\tau_0\mapsto(23)$, $\tau_2\mapsto(12)$, and $\tau_1\mapsto1$ in $S_3$. Each image square is  $1$, and the images of $\tau_0\tau_1$, $\tau_0\tau_2$, and $\tau_1\tau_2$ have orders $2,3,2$, respectively. Therefore, the map defines a homomorphism $\pi:G_\Gamma\to S_3$. Since $(23)$ and $(12)$ generate $S_3$, $\pi$ is surjective.

Let $x=\pi(\tau_3)$. Since $\tau_3^2=1$, we have $x^2=1$. Also, $m_{13}=3$ gives $(\tau_1\tau_3)^3=1$. Since $\pi(\tau_1)=1$, applying $\pi$ gives $x^3=1$. As $x^3=x^2x=x$, we obtain $x=1$.
Deleting color $2$ gives $G_\Gamma=\langle\tau_0,\tau_1,\tau_3\rangle$. It follows that $\pi(G_\Gamma)=\langle(23),1,1\rangle=\langle(23)\rangle$, which has order $2$. This contradicts the surjectivity of $\pi:G_\Gamma\to S_3$. Therefore, the case $d=4$ is impossible.

\smallskip
\noindent\textbf{Subcase $d=5$.}
The diagram $D-3$ has type $H_3$, so $|G_\Gamma|=120$ and $p=60$. Let $a_0=(13)(24)$, $a_1=(14)(23)$, and $a_2=(15)(24)$. The products $a_0a_1$, $a_0a_2$, and $a_1a_2$ have orders $2$, $3$, and $5$, respectively. The elements $a_0,a_1,a_2$ generate a subgroup of $A_5$ whose order is divisible by $30$. Since $A_5$ has no subgroup of index $2$, they generate $A_5$. It follows that $(a_0,1),(a_1,1),(a_2,1)$ generate $A_5\times\mathbb Z_2$. They also satisfy the Coxeter relations of the generating set $\{\tau_0,\tau_1,\tau_2\}$. Therefore, we get a surjective homomorphism $\delta:G_\Gamma\to A_5\times\mathbb Z_2$ such that $\delta(\tau_i)=(a_i,1)$ for $i=0,1,2$. Both groups have order $120$, so this homomorphism is an isomorphism.

Let $\tau_3=(a,\varepsilon)$ under this isomorphism. Since $\tau_1\tau_3=(a_1a,1+\varepsilon)$ and it has order $3$ , we get $\varepsilon=1$. Since $\tau_2\tau_3$ has order $2$, $a$ commutes with $a_2=(15)(24)$. It follows that $a$ fixes $3$. Since $a^2=1$ and $a$ is even permutation, the possible values of $a$ are $1$, $(15)(24)$, $(12)(45)$, and $(14)(25)$. The first gives $\operatorname{ord}(a_1a)=2$, and the second gives $\tau_3=\tau_2$, which are not possible. If $a=(12)(45)$, then $a_1a$ is a $5$-cycle, which contradicts $m_{13}=3$. The only remaining possibility is $a=(14)(25)$. We also have $\langle \tau_j:j\neq i\rangle \cong A_5 \times \mathbb{Z}_2 \cong  G_\Gamma$ for every $i\in \Delta_3$. This proves~$(iii)$.
\end{proof}

\begin{theorem}\label{thm:manifold-identification-general}
Let $n\geq3$, and let $(\Gamma,\gamma)$ be a Cayley crystallization of a connected closed  $n$-manifold $M$, with $|V(\Gamma)|=2p$. Let $G_\Gamma=\langle\tau_0,\ldots,\tau_n\rangle$. Then one of the following holds.
\begin{enumerate}[(i)]
\item  $M\cong\Sp^n$.

\item The graph $\Gamma$ is isomorphic to $\operatorname{Cay}\left(\mathbb Z_2^n;e_1,\ldots,e_n,e_1+\cdots+e_n\right)$, and $M\cong\mathbb{R}P^n$. 

\item The graph $\Gamma$ is isomorphic to $\operatorname{Cay}\left(S_{n+1};s_1,\ldots,s_n,(1\;\;n+1)\right)$, where $s_i=(i\;\;i+1)$ for $1\leq i\leq n$, and $M\cong \mathbb T^n=(\Sp^1)^n$. 

\item We have $n=3$. The graph $\Gamma$ is isomorphic to $\operatorname{Cay}\left(A_5\times\mathbb Z_2;\tau_0,\tau_1,\tau_2,\tau_3\right)$, and $M$ is homeomorphic to the closed orientable hyperbolic $3$-manifold $M_1$ associated with the tetrahedral Coxeter group $C(5,5;2,2;3,3)$, where $\tau_0=((13)(24),1)$, $\tau_1=((14)(23),1)$, $\tau_2=((15)(24),1)$, and $\tau_3=((14)(25),1)$. 
\end{enumerate}
\end{theorem}

\begin{proof}
Since $\Gamma$ is a Cayley crystallization, it follows from \Cref{prop:equality-regular-action} that $\Gamma$ can be considered as the colored Cayley graph $\operatorname{Cay}(G_\Gamma;\tau_0,\ldots,\tau_n)$. If two color involutions coincide, then \Cref{cor:repeated-involutions-sphere} gives $M\cong\Sp^n$.  This proves $(i)$.

Suppose now that the color involutions are pairwise distinct. We consider the possibilities given by \Cref{lem:algebraic-classification-distinct-general}. Since \Cref{lem:algebraic-classification-distinct-general} gives $\Gamma\cong\operatorname{Cay}\left(\mathbb Z_2^n;e_1,\ldots,e_n,e_1+\cdots+e_n\right)$, applying \Cref{lem:projective-space-cayley}, we obtain $M\cong \mathbb{R}P^n$. This proves $(ii)$.  For $(iii)$, from \Cref{lem:algebraic-classification-distinct-general}, we have $\Gamma\cong\operatorname{Cay}\left(S_{n+1};s_1,\ldots,s_n,(1\;\;n+1)\right)$, where $s_i=(i\;\;i+1)$ for $1\leq i\leq n$. By  \Cref{lem:torus-triangulations-coincide}, we have $M\cong \mathbb T^n$. 

It remains to prove $(iv)$. By \Cref{lem:algebraic-classification-distinct-general}, we have $n=3$, and after a suitable identification of $G_\Gamma$ with $A_5\times\mathbb Z_2$, the four color involutions are $\tau_0=((13)(24),1)$, $\tau_1=((14)(23),1)$, $\tau_2=((15)(24),1)$, and $\tau_3=((14)(25),1)$, where $\mathbb Z_2$ is written additively.

We first relate these involutions to the hyperbolic tetrahedral Coxeter group $C=C(5,5;2,2;3,3)$ considered by Zimmermann in \cite{Zimmermann2020}. Let $P$ be the corresponding hyperbolic Coxeter tetrahedron with faces $F_0,F_1,F_2,F_3$, and let $s_i$ denote reflection across the hyperbolic plane containing $F_i$. Thus, $s_i$ fixes $F_i$ pointwise, maps $P$ to the adjacent tetrahedron across $F_i$, and satisfies $s_i^2=1$. If the dihedral angle between $F_i$ and $F_j$ is $\pi/m$, then the product $s_is_j$ has order $m$. We number the faces so that
$$
\begin{gathered}
\operatorname{ord}(s_0s_1)=\operatorname{ord}(s_2s_3)=2,\\
\operatorname{ord}(s_0s_2)=\operatorname{ord}(s_1s_3)=3,\\
\operatorname{ord}(s_0s_3)=\operatorname{ord}(s_1s_2)=5.
\end{gathered}
$$
Thus,
$$
\begin{aligned}
C=\langle s_0,s_1,s_2,s_3\mid\;&s_0^2=s_1^2=s_2^2=s_3^2=1,\ 
(s_0s_1)^2=(s_2s_3)^2=1,\\
&(s_0s_2)^3=(s_1s_3)^3=1,\ 
(s_0s_3)^5=(s_1s_2)^5=1\rangle.
\end{aligned}
$$

The four color involutions satisfy
$$
\begin{gathered}
\operatorname{ord}(\tau_0\tau_1)=\operatorname{ord}(\tau_2\tau_3)=2,\\
\operatorname{ord}(\tau_0\tau_2)=\operatorname{ord}(\tau_1\tau_3)=3,\\
\operatorname{ord}(\tau_0\tau_3)=\operatorname{ord}(\tau_1\tau_2)=5.
\end{gathered}
$$
Therefore, the elements $\tau_0,\tau_1,\tau_2,\tau_3$ satisfy all the defining relations of $C$, and the map $s_i\mapsto\tau_i$ defines a homomorphism $\varphi:C\longrightarrow A_5\times\mathbb Z_2$. Since $\tau_0,\tau_1,\tau_2,\tau_3$ generate $A_5\times\mathbb Z_2$, $\varphi$ is surjective.

Let $K=\ker\varphi$. Since $\varphi$ is surjective, $C/K\cong A_5\times\mathbb Z_2$. Therefore, $K$ is a normal subgroup of index $120$ in $C$. By \cite[Theorem~2.2(iii)]{Zimmermann2020}, the closed orientable hyperbolic $3$-manifold $M_1$ is the quotient of $\mathbb H^3$ by the unique normal subgroup of index $120$ in $C$. Therefore $M_1=\mathbb H^3/K$.

We now describe the tetrahedral decomposition of $M_1$. In \cite{Zimmermann1993}, the author constructs a polyhedron from $120$ copies of the hyperbolic tetrahedron. The reflections $s_0,s_1,s_2,s_3$ generate the Coxeter tiling of $\mathbb H^3$ by copies of the hyperbolic tetrahedron. After taking the quotient by $K$, the tetrahedra are indexed by the elements of $C/K\cong A_5\times\mathbb Z_2$. Two tetrahedra $gP$ and $hP$ have the same image in $\mathbb H^3/K$  when $hg^{-1}\in K$.

Under this indexing, if a tetrahedron is indexed by the coset $gK\in C/K$, then the tetrahedron adjacent to it across its face of color $i$ is indexed by $gs_iK$. Thus, crossing a face of color $i$ corresponds to right multiplication by $s_iK$ in the quotient group $C/K$. Under the isomorphism $C/K\cong A_5\times\mathbb Z_2$ induced by $\varphi$, the element $s_iK$ corresponds to $\varphi(s_i)=\tau_i$. Therefore, the tetrahedra indexed by $\varphi(g)$ and $\varphi(g)\tau_i$ share a face of color $i$. Thus, the colored dual graph of this tetrahedral decomposition is $\operatorname{Cay}\left(A_5\times\mathbb Z_2;\tau_0,\tau_1,\tau_2,\tau_3\right)$.

We also have $\Gamma\cong\operatorname{Cay}\left(A_5\times\mathbb Z_2;\tau_0,\tau_1,\tau_2,\tau_3\right)$. Thus, $\Gamma$ is  isomorphic to the colored dual graph of the tetrahedral decomposition of $M_1$. Consequently, the manifold represented by $\Gamma$ is  homeomorphic to $M_1$. This proves case~$(iv)$.
\end{proof}

\begin{corollary}\label{cor:dimension-at-least-three}
Let $M$ be a closed connected  $n$-manifold, where $n\geq3$. Then $M$ admits a Cayley crystallization if and only if it is  homeomorphic to $\Sp^n$, $\mathbb{R}P^n$, $\mathbb T^n$, and when $n=3$, the closed orientable hyperbolic $3$-manifold $M_1$ associated with the tetrahedral Coxeter group $C(5,5;2,2;3,3)$.
\end{corollary}

\begin{proof}
Suppose first that $M$ admits a Cayley crystallization $\Gamma$. Then \Cref{thm:manifold-identification-general} gives the stated manifolds.

Conversely, the standard two-vertex crystallization of $\Sp^n$ is a Cayley crystallization. By \Cref{lem:projective-space-cayley,lem:torus-triangulations-coincide}, $\mathbb{R}P^n$ and $\mathbb T^n$ admit Cayley crystallizations. For $M_1$, a Cayley crystallization is discussed in the proof of case~$(iv)$ of \Cref{thm:manifold-identification-general}.
\end{proof}

\begin{proof}[Proof of \Cref{thm:main result}]
For $n=2$, the result follows from \Cref{cor:dimension-two-orders}.
For $n\geq3$, it follows from \Cref{cor:dimension-at-least-three}.
\end{proof}

\section{Future Directions}

The results obtained in the article suggest several questions about the relation between the topology represented by a regular edge-colored graph and the permutation group generated by its color involutions.

\begin{question}
{\rm Let $\Gamma$ and $\Gamma'$ be crystallizations of the same closed  manifold $M$, with $|V(\Gamma)|=2p$ and $|V(\Gamma')|=2p'$, where $p<p'$. Under what additional conditions do we have
$|G_\Gamma|<|G_{\Gamma'}|$? More generally, how does the order of the color group change under dipole moves, and which dipole moves preserve the Cayley condition
$|G_\Gamma|=|V(\Gamma)|$?}
\end{question}

\begin{question}
{\rm Let $\tau_0,\ldots,\tau_n\in S_{2p}$ be fixed-point-free involutions. Suppose that, for every $i\in\Delta_n$, the subgroup
$\langle\tau_j:j\neq i\rangle$ acts transitively on $\{1,\ldots,2p\}$. These conditions give a contracted $(n+1)$-regular colored graph. What additional group-theoretic conditions guarantee that its associated colored complex is a closed  $n$-manifold? }
\end{question}

\begin{question}
{\rm For fixed $n$ and $p$, how many crystallizations with $2p$ vertices exist up to graph isomorphism and a permutation of the colors? Can we count the tuples
$(\tau_0,\ldots,\tau_n)$ of fixed-point-free involutions in $S_{2p}$ that determine crystallizations, up to conjugation in $S_{2p}$ and a permutation of the involutions? How does this number change when the represented manifold is fixed?}
\end{question}

\begin{question}
{\rm For a crystallization $\Gamma$ and a vertex $v$, put
$s(\Gamma)=|(G_\Gamma)_v|$. Since the action of $G_\Gamma$ is transitive, this number is independent of the choice of $v$ and
$|G_\Gamma|=|V(\Gamma)|s(\Gamma)$. For a fixed manifold $M$, which integers can occur as $s(\Gamma)$? Is the set of these integers unbounded? If
$$
a(M)=\min\{|G_\Gamma|:\Gamma\text{ is a crystallization of }M\},
$$
is $a(M)$ always attained by a crystallization having the minimum number of vertices? Can we characterize the manifolds satisfying
$a(M)=2k(M)+2$ where $k(M)$ is the gem-complexity of $M$?}
\end{question}

\begin{question}
{\rm Which closed pseudomanifolds or closed homology manifolds admit Cayley crystallizations? }
\end{question}

\bigskip

\noindent {\bf Acknowledgement:} The first author is supported by the institute fellowship at IIT Delhi.  The second  author is supported by United Arab Emirates University under  grant UPAR  G00005447.  The third author is supported by the Ministry of Education of the Slovak Republic under grant VEGA 2/0056/25.

\smallskip

\noindent {\bf Data availability:} The authors declare that all data supporting the findings of this study are available within the article.

\smallskip

 \noindent\textbf{Use of  AI.} During the preparation of this article, the authors used OpenAI ChatGPT (free version) for typesetting and grammar.

\smallskip

\noindent {\bf Conflict of interest:} No potential conflict of interest was reported by the authors.

\smallskip

{

\end{document}
\begin{thebibliography}{999}



\bibitem{AgarwalBasak2025}
 A. Agarwal, and  B. Basak,  Regular genus of $\mathbb {S}^ 2\times\mathbb {S}^ 1\times\mathbb {S}^ 1$, $4 $-torus, and small covers over $\Delta^ 2\times\Delta^ 2$, preprint, arXiv:2506.01315 (2025).


 \bibitem{AvvakumovKarasev2025}
S. Avvakumov and R. Karasev,
Tensor rank of the determinant and periodic triangulations of $\mathbb{R}^n$,
arXiv:2509.22333 (2025).

\bibitem{Bandieri2009}
P.~Bandieri, P.~Cristofori and C.~Gagliardi,
Nonorientable 3-manifolds admitting colored triangulations with at most 30 tetrahedra,
\textit{J. Knot Theory Ramifications} 18 (2009), 381–395.





\bibitem{BasakCasali}
 B. Basak, and  M. R. Casali, Lower bounds for regular genus and gem-complexity of PL 4-manifolds, {\em Forum Mathematicum}, vol. 29, no. 4, 2017, pp. 761-773.

\bibitem{BasakDatta2014}
B.~Basak and B.~Datta,
Minimal crystallizations of 3-manifolds,
\textit{Electron. J. Combin.} 21 (2014), no.~1, Paper 1.61, 25 pp.

\bibitem{BasakSpreer2016}
B.~Basak and J.~Spreer,
Simple crystallizations of 4-manifolds,
\textit{Adv. Geom.} 16 (2016), no.~1, 111–130.






\bibitem{BrachoMontejano1987}
J.~Bracho and L.~Montejano,
The combinatorics of colored triangulations of manifolds,
\textit{Geom. Dedicata} 22 (1987), 303--328.






\bibitem{cc23} M. R. Casali and P. Cristofori, Classifying compact 4-manifolds via generalized regular genus and $G$-degree, {\em Ann. Inst. Henri Poincar\'{e} D} { 10 (1)} (2023), 121--158.


\bibitem{CasaliCristofori2015}
M.~R.~Casali and P.~Cristofori,
Cataloguing PL 4-manifolds by gem-complexity,
\textit{Electron. J. Combin.} 22 (2015), no.~4, Paper 4.25, 25 pp.

\bibitem{CasaliCristoforiGagliardi2016}
M.~R.~Casali, P.~Cristofori and C.~Gagliardi,
PL 4-manifolds admitting simple crystallizations: framed links and regular genus,
\textit{J. Knot Theory Ramifications} 25 (2016), no.~4, 1–14.




\bibitem{CasaliGrasselli1991}
M.~R.~Casali and L.~Grasselli,
2-symmetric crystallizations and 2-fold branched coverings of $\Sp^3$,
\textit{Discrete Math.} 87 (1991), 9--22.


\bibitem{CavicchioliSpaggiari2007}
A.~Cavicchioli and F.~Spaggiari,
On the genus of real projective spaces,
\textit{Arch. Math.} 89 (2007), 570--576.

\bibitem{Coxeter}
H.S. Coxeter,  Discrete groups generated by reflections, {\it Annals of Mathematics}, 35(3) (1934),  pp. 588-621.





\bibitem{Davis}
 M.W. Davis, The geometry and topology of Coxeter groups, LMS Monographs 32, Princeton University Press, 2012.

 \bibitem{fg82i}  M. Ferri and C. Gagliardi, Crystallisation moves, {\em Pacific J. Math.} { 100 (1)} (1982), 85--103.

\bibitem{FerriGagliardi1982}
M.~Ferri and C.~Gagliardi,
The only genus zero $n$-manifold is $\mathbb{S}^n$,
\textit{Proc. Amer. Math. Soc.} 85 (1982), 638–642.

\bibitem{FerriGagliardiGrasselli1986}
M.~Ferri, C.~Gagliardi and L.~Grasselli,
A graph-theoretic representation of PL-manifolds – A survey on crystallizations,
\textit{Aequationes Math.} 31 (1986), 121–141.

\bibitem{Gagliardi1979} 
C. Gagliardi, A combinatorial characterization of $3$-manifold crystallizations, {\em Boll. Un. Mat. Ital. A} 16 (1979), 441–449.

\bibitem{Gagliardi1979FundamentalGroup}
C.~Gagliardi,
How to deduce the fundamental group of a closed $n$-manifold from a contracted triangulation,
\textit{J. Combin. Inform. System Sci.} 4 (1979), 237--252.

\bibitem{Gagliardi1981}
C.~Gagliardi,
Extending the concept of genus to dimension $n$,
\textit{Proc. Amer. Math. Soc.} 81 (1981), 473–481.



\bibitem{Pezzana1974}
M.~Pezzana,
Sulla struttura topologica delle varietà compatte,
\textit{Atti Sem. Mat. Fis. Univ. Modena} 23 (1974), 269–277.

\bibitem{rs72} C. P. Rourke and B. J. Sanderson, Introduction to piecewise-linear topology, Springer Verlag, New York - Heidelberg (1972).

\bibitem{Vince1983Regular}
A.~Vince,
Regular combinatorial maps,
\textit{J. Combin. Theory Ser. B} 35 (1983), 256--277.


\bibitem{Zimmermann1993}
B.~P.~Zimmermann, On a hyperbolic 3-manifold with some special properties,
\textit{Math. Proc. Cambridge Philos. Soc.} 113 (1993), 87--90.

\bibitem{Zimmermann2020}
B.~P.~Zimmermann,
Tetrahedral Coxeter groups, large group-actions on $3$-manifolds and equivariant Heegaard splittings, 
\textit{Rend. Istit. Mat. Univ. Trieste} 52 (2020), 601–612.



 \end{thebibliography}
